\documentclass{optica-article}

\makeatletter
\definecolor{authorcolor}{RGB}{105,105,105}
\definecolor{urlblue}{RGB}{46,46,177}
\def\@journalname{Optica Journal}
\makeatother
\articletype{Research Article}

\usepackage{bm,booktabs,float,algorithm,algorithmic}
\theoremstyle{definition}
\newtheorem{theorem}{Theorem}
\newtheorem{proposition}{Proposition}
\newtheorem{lemma}{Lemma}

\begin{document}

\title{Optical field prediction via physics-guided
intensity-only atmospheric turbulence channel estimation}

\author{Maoke Miao,\authormark{1,*}
Jingnan Cao,\authormark{2}
Keyu Huang,\authormark{3}
Xinyu Zhang,\authormark{4}
and Xiao-Yu Chen\authormark{5}}

\address{%
\authormark{1}Foundation Science Education Center,
Hangzhou City University, Hangzhou 310015, China\\
\authormark{2}TechX Academy, Shenzhen Polytechnic University,
Shenzhen 518000, China\\
\authormark{3}School of Computer and Computing Science,
Hangzhou City University, Hangzhou 310015, China\\
\authormark{4}Department of Communications and Networking,
Aalto University, Espoo 02150, Finland\\
\authormark{5}School of Information and Electrical Engineering,
Hangzhou City University, Hangzhou 310015, China}

\email{\authormark{*}miaomk@hzcu.edu.cn}

\begin{abstract*}
Atmospheric turbulence distorts optical fields,
limiting the performance of classical and quantum
free-space optical communication, as well as
optical imaging and sensing.
We present a physics-guided framework for estimating
the propagation operator of a distributed atmospheric
turbulence channel from intensity-only measurements.
By exploiting the spatial covariance of turbulence
phase screens, we reduce the dimensionality of
channel estimation and combine complementary
transmitter-side coherent probing and receiver-side
phase diversity with probabilistic multi-start
optimization.
Numerical simulations of a 2-km link using
28 intensity images demonstrate high complex-field
prediction fidelities for previously unseen scalar
and vector Laguerre--Gaussian beams under weak
and moderate turbulence.
At $C_n^2=10^{-13}\,\mathrm{m}^{-2/3}$,
the mean amplitude fidelities of scalar beams
range from 0.62 to 0.88.
\end{abstract*}

\section{Introduction}

Free-space links have attracted growing interest in
both classical optical and quantum communications
owing to their flexible deployment and suitability for
terrestrial, airborne, and satellite applications.
Compared with fiber-based links, they are particularly
attractive in remote areas and environments where
fiber deployment is impractical. Their performance,
however, is strongly affected by atmospheric
turbulence. Random refractive-index fluctuations
introduce phase aberrations, scintillation, and beam
wander, thereby degrading received power, coupling
efficiency, and link reliability. These effects are
particularly challenging in long-range and dynamically
varying channels, where the optical field evolves
through distributed turbulence
\cite{Andrews2005,Schmidt2010,Czerwinski2025FSOAtmospheric}.

To improve the performance of free-space links under
atmospheric turbulence, various techniques have been
developed, including adaptive optics, pilot-assisted
coherent detection, and turbulence-resilient
structured-light encoding
\cite{Ren2014Adaptive,Zhang2021Pilot,Zhu2021Vector}.
Structured light is of particular interest because
its spatial degrees of freedom offer additional
dimensions for information encoding in classical
and quantum optical communication systems
\cite{Forbes2021Structured,Forbes2025QuantumStructured}.
Structured optical fields include
Hermite--Gaussian (HG) and Laguerre--Gaussian (LG)
modes, beams carrying orbital angular momentum (OAM),
and vector beams \cite{RosalesGuzman2024Cookbook}.
However, turbulence-induced phase fluctuations,
together with diffraction, can distort the spatial
distributions of amplitude, phase, and polarization
that carry information in these fields and introduce
coupling between spatial modes.
Accurately characterizing the resulting transformations
of complex optical fields is therefore important for
classical optical and quantum communication, as well
as optical imaging and sensing
\cite{Scarfe2025Adaptive,Wang2023TurbulenceImaging,
Guo2024Wavefront}.

For a given linear optical channel, the same
propagation operator governs the spatial-mode
transformations of classical and quantum optical
signals. Classical probe fields have been used to
guide adaptive-optics correction of both classical
OAM beams and quantum optical signals
\cite{Ren2014Adaptive,Liu2019QuantumAO}, while
classical vector fields have been employed to
characterize spatial-mode transformations in
turbulent quantum links
\cite{Ndagano2017ClassicalQuantum}.
These studies demonstrate that information about
a turbulent channel can be obtained from classical
probe fields and subsequently used to characterize
or compensate other optical signals.

Conventional closed-loop adaptive optics improves
the received optical field through measurement
feedback without necessarily estimating the
underlying propagation operator. Recovering the
output field for a particular input does not
determine the channel operator itself.
Recent studies have demonstrated recursive
least-squares estimation of atmospheric transmission
matrices for optimizing received optical power
and single-mode fiber coupling efficiency
~\cite{Sorelli2025Online,Peters2026Realtime}.
These approaches directly estimate the transmission
matrix between a finite set of input spatial modes
and receiver-side pixel modes from complex-field
measurements, without explicitly incorporating
the distributed phase-screen propagation model
into the estimation process.
Although intensity-based characterization of
linear-optical networks has been demonstrated
using classical light~\cite{RahimiKeshari2013Direct},
its extension to distributed atmospheric turbulence
channels remains challenging owing to the high
dimensionality of the propagation operator and
the lack of direct phase information.
Thus, to the best of our knowledge, estimating the
propagation operator of a distributed atmospheric
turbulence channel from intensity-only measurements
remains largely unexplored.

In this work, we develop a physics-guided framework
for atmospheric turbulence channel estimation from
intensity-only measurements, enabling complex-field
prediction under the same turbulence realization.
The main contributions of this work are threefold:

\begin{enumerate}
    \item By exploiting the physical structure of atmospheric
turbulence channels and the spatial covariance
of phase screens, we use principal component
analysis (PCA) to reformulate the estimation of
the optical propagation operator as the estimation
of a reduced set of physical coefficients.

    \item We establish the theoretical complementarity
between transmitter-side (TX) coherent probing and
receiver-side (RX) phase diversity in resolving
intra-row and inter-row relative-phase ambiguities,
respectively. Based on this complementarity,
we design an intensity-only measurement scheme
for atmospheric turbulence channel estimation.

    \item To address the initialization sensitivity
of nonlinear and nonconvex channel estimation,
we develop a probabilistic multi-start strategy
based on Gaussian prior sampling and
Levenberg--Marquardt (LM) refinement.
We demonstrate the predictive capability of the
estimated channel for previously unseen scalar
and vector LG beams.
\end{enumerate}

The remainder of this paper is organized as follows.
Section~2 presents the theoretical framework.
Section~3 describes the measurement design and
channel estimation method.
Section~4 presents the numerical results and
discussion, and Section~5 concludes the paper.

\section{Theoretical Framework}

Throughout this paper, bold lowercase and uppercase
letters denote vectors and matrices, respectively.
$(\cdot)^{\mathsf T}$, $(\cdot)^\dagger$, and
$(\cdot)^*$ denote the transpose, Hermitian
transpose, and complex conjugate, respectively,
and $\mathrm i$ is the imaginary unit.
$\|\cdot\|_2$ and $\|\cdot\|_F$ denote the Euclidean
norm of a vector and the Frobenius norm of a matrix,
respectively, and $|\cdot|^{\odot 2}$ denotes the
element-wise squared modulus.
The operators $\operatorname{vec}(\cdot)$,
$\operatorname{diag}(\cdot)$, $\operatorname{Tr}(\cdot)$,
and $\operatorname{rank}(\cdot)$ denote vectorization,
diagonal matrix formation from a vector, the trace,
and the rank, respectively.
$\mathbf I_d$ denotes the $d\times d$ identity matrix,
with the subscript omitted when the dimension is
clear from the context, and $\mathbf 0$ denotes
the zero vector or matrix of appropriate dimensions.
$\mathcal N(\boldsymbol\mu,\boldsymbol\Sigma)$ denotes
the Gaussian distribution with mean $\boldsymbol\mu$
and covariance $\boldsymbol\Sigma$.
$\mathbb R$ and $\mathbb C$ denote the fields of real
and complex numbers, respectively.

\subsection{Statistical Physics-Based Representation
of Atmospheric Turbulence Channels}
\label{subsec:physical-channel-representation}

Let $\mathbf x,\mathbf y\in\mathbb C^n$ denote
the discretized complex input and output optical
fields, respectively. For a given realization of
atmospheric turbulence, the optical propagation
process can be expressed as
\begin{equation}
\mathbf y=\mathbf H\mathbf x,
\label{eq:channel-model}
\end{equation}
where $\mathbf H\in\mathbb C^{n\times n}$
represents the optical propagation operator and
$n$ is the total number of transverse spatial samples.
To reduce the dimensionality of the channel estimation
problem, we exploit the underlying physical structure
of atmospheric turbulence.

According to the split-step Fourier propagation
model~\cite{Fleck1976,Schmidt2010},
distributed atmospheric turbulence can be
represented by successive free-space diffraction
and random phase modulation operations.
For a propagation path discretized into $S$ layers,
the channel operator is expressed as
\begin{equation}
\mathbf H
=
(\mathbf T_S\mathbf D_S)
\cdots
(\mathbf T_1\mathbf D_1),
\label{eq:physical-channel}
\end{equation}
where $\mathbf D_s$ and $\mathbf T_s$ denote
the deterministic free-space diffraction operator
preceding the $s$th phase screen and the
corresponding turbulence-induced phase modulation
operator, respectively.
Under the paraxial approximation,
$\mathbf D_s$ is given by~\cite{Schmidt2010,Goodman2017}
\begin{equation}
\begin{aligned}
\mathbf D_s
&=\mathbf F^\dagger\mathbf P_{\Delta z_s}\mathbf F,\\
\mathbf P_{\Delta z_s}
&=\operatorname{diag}
\left(
\left\{
e^{-\mathrm i\pi\lambda\Delta z_s
(f_{x,m}^2+f_{y,m}^2)}
\right\}_{m=1}^{n}
\right),
\end{aligned}
\label{eq:diffraction-operator}
\end{equation}
where $\mathbf F\in\mathbb C^{n\times n}$
is the unitary two-dimensional discrete Fourier
transform (DFT) matrix defined in Section~S2.4 of Supplement 1,
$\lambda$ is the optical wavelength,
$\Delta z_s$ is the propagation distance, and
$(f_{x,m},f_{y,m})$ are the transverse spatial
frequencies.
The global propagation phase factor
$e^{\mathrm i k_0\Delta z_s}$, where
$k_0=2\pi/\lambda$, is omitted because it
affects neither intensity measurements nor field fidelity.

The phase modulation operator is given by
\begin{equation}
\mathbf T_s
=
\operatorname{diag}
\left(
\exp(\mathrm i\boldsymbol\phi_s)
\right),
\label{eq:phase-modulation}
\end{equation}
where $\boldsymbol\phi_s\in\mathbb R^n$ denotes
the phase screen.
Since both $\mathbf D_s$ and $\mathbf T_s$ are
unitary under the lossless propagation model,
$\mathbf H$ is also unitary, satisfying
$\mathbf H^\dagger\mathbf H=\mathbf I_n$.
Any additional propagation from the last phase
screen to the receiver plane is incorporated
into the measurement model.
Since the free-space diffraction operators
are determined by known propagation conditions,
the unknown channel is parameterized by
the distributed random phase screens.

Nevertheless, directly estimating all $Sn$
phase-screen elements remains computationally
demanding.
The key observation is that atmospheric turbulence
phase screens exhibit intrinsic spatial
correlations governed by the underlying
turbulence spectrum~\cite{Andrews2005,Peters2025}.
In particular, under the modified von K\'arm\'an
spectral model, the phase power spectral density
is given by~\cite{Lohani2020,Schmidt2010}
\begin{equation}
\Phi_\phi(f)
=
0.023r_0^{-5/3}
\frac{\exp[-(f/f_m)^2]}
{(f^2+f_0^2)^{11/6}},
\label{eq:phase-psd}
\end{equation}
where $f$ denotes the radial spatial frequency,
$r_0$ is the Fried coherence length,
$f_0=1/L_0$, $f_m=5.92/(2\pi l_0)$,
and $L_0$ and $l_0$ are the outer and inner
scales of turbulence, respectively.
For a homogeneous propagation layer of thickness
$\Delta z$, with refractive-index structure parameter
$C_n^2$, the Fried coherence length satisfies
$r_0^{-5/3}=0.423k_0^2C_n^2\Delta z$~\cite{Andrews2005,Fried1966}.

An important property of Eq.~\eqref{eq:phase-psd}
is that the phase power spectral density scales
linearly with the turbulence strength $C_n^2$
when the remaining physical parameters are fixed.
Consequently, the phase-screen covariance
satisfies the scaling relation
\begin{equation}
\mathbf C_\phi(C_n^2)
=
\frac{C_n^2}{C_{n,\mathrm{ref}}^2}
\mathbf C_{\phi,\mathrm{ref}},
\label{eq:covariance-scaling}
\end{equation}
where $\mathbf C_{\phi,\mathrm{ref}}$ denotes
the covariance matrix at a reference turbulence
strength $C_{n,\mathrm{ref}}^2$.
This relation implies that phase screens at
different turbulence strengths share a common
spatial eigenbasis, with their covariance
eigenvalues scaling proportionally to $C_n^2$.

For equal-thickness layers with fixed spectral and
sampling parameters, we therefore use a common
PCA basis across turbulence strengths.

Let $\mathbf V_{r,\mathrm{ref}}\in\mathbb R^{n\times r}$
contain the leading $r$ eigenvectors of
$\mathbf C_{\phi,\mathrm{ref}}$,
and let
$\boldsymbol\Lambda_{r,\mathrm{ref}}\in\mathbb R^{r\times r}$
denote the corresponding diagonal eigenvalue matrix.
The phase screen of the $s$th layer can then
be approximated as
\begin{equation}
\boldsymbol\phi_s
\approx
\sqrt{\gamma_s}
\mathbf V_{r,\mathrm{ref}}
\boldsymbol\Lambda_{r,\mathrm{ref}}^{1/2}
\boldsymbol\xi_s,
\qquad
\gamma_s=
\frac{C_{n,s}^2}{C_{n,\mathrm{ref}}^2},
\label{eq:pca-phase-representation}
\end{equation}
where $C_{n,s}^2$ denotes the turbulence strength
of the $s$th layer and
$\boldsymbol\xi_s\sim\mathcal N(\mathbf 0,\mathbf I_r)$
independently across layers under the Gaussian phase-screen model.
Importantly, the PCA basis is determined solely
by the phase-screen statistics and is independent
of the input optical fields.

\indent Substituting Eq.~\eqref{eq:pca-phase-representation}
into Eq.~\eqref{eq:physical-channel},
we obtain the reduced-dimensional physical
channel model
\begin{equation}
\mathbf H_{\mathrm{PCA}}(\boldsymbol\xi)
=
\bigl(\mathbf T_S(\boldsymbol\xi_S)\mathbf D_S\bigr)
\cdots
\bigl(\mathbf T_1(\boldsymbol\xi_1)\mathbf D_1\bigr),
\label{eq:pca-channel-model}
\end{equation}
where
$\boldsymbol\xi=
[\boldsymbol\xi_1^{\mathsf T},\ldots,
\boldsymbol\xi_S^{\mathsf T}]^{\mathsf T}
\in\mathbb R^{Sr}$.
This representation reduces the number of unknown
physical parameters from $Sn$ to $Sr$.

We estimate the optical propagation operator through
its physical coefficients, yielding
$\widehat{\mathbf H}
=\mathbf H_{\mathrm{PCA}}(\widehat{\boldsymbol\xi})$.
For an input field $\mathbf x$ not used in channel
estimation, the predicted output field is given by
\begin{equation}
\widehat{\mathbf y}
=
\widehat{\mathbf H}\mathbf x.
\label{eq:optical-field-prediction}
\end{equation}
\noindent\textbf{Remark (Statistical validation of PCA).}
The statistical accuracy of this reduced-dimensional
representation is evaluated through the phase
structure function.
As shown in Fig.~S1 of Supplement 1
(Supplementary Note~S1), retaining only 64 PCA
modes on a $384\times384$ spatial grid yields
an overall normalized phase-structure-function
error of approximately $2.7\%$ at the reference
turbulence strength.
Figure~S2 further shows that the structure-function
error decreases with increasing truncation rank
across different turbulence strengths, supporting
the use of a shared PCA basis.
This statistical agreement does not by itself
guarantee output-field fidelity.

\subsection{Complementary Intensity Measurements for Channel Identification}
\label{subsec:complementary-measurements}

Having established a reduced-dimensional physical
representation of atmospheric turbulence channels,
we next investigate how intensity-only measurements
can provide the phase information required for
channel identification.
Analogous to pilot-assisted channel estimation
in conventional communication systems~\cite{Zhou2026},
known complex optical fields can be employed as
probing signals to characterize an unknown optical
propagation channel.
However, unlike direct complex-field measurements,
intensity detection does not explicitly preserve
the phase information of the received optical fields.

To establish a general measurement principle,
we first consider an arbitrary complex optical
channel $\mathbf H\in\mathbb C^{n\times n}$,
without imposing any specific statistical or
physical structure.
Let
\begin{equation}
\mathbf P=[\mathbf p_1,\ldots,\mathbf p_K]
\in\mathbb C^{n\times K},
\qquad
\mathbf Y=\mathbf H\mathbf P
\label{eq:received-field-matrix}
\end{equation}
denote the input probing matrix and the corresponding
received complex-field matrix, respectively.
The $j$th column of $\mathbf Y$ is given by
$\mathbf y_j=\mathbf H\mathbf p_j$, representing
the output field associated with the $j$th input
probe $\mathbf p_j$.

Direct intensity measurements provide only
$|\mathbf Y|^{\odot 2}$, leaving the relative
phases between its elements undetermined.
To resolve these phase ambiguities,
we introduce two complementary measurement
mechanisms: TX coherent probing and RX optical
phase diversity, as illustrated in Fig.~S3
of Supplement 1.

Specifically, taking $\mathbf p_1$ as the reference
probe, we consider two coherent superpositions,
$\mathbf p_1+\mathbf p_j$ and
$\mathbf p_1+\mathrm i\mathbf p_j$,
for $j=2,\ldots,K$.
The corresponding intensity measurements encode
the real and imaginary parts of the intra-row
complex correlation
\begin{equation}
C_{r,1j}
=
Y_{r1}Y_{rj}^{*},
\label{eq:tx-relative-phase}
\end{equation}
where $Y_{rj}$ denotes the $(r,j)$th element of
$\mathbf Y$. In this subsection, $r$ indexes spatial
samples and is distinct from the PCA truncation rank.
As established in Lemma~1 of Supplementary
Note~S2, these correlations enable the recovery
of intra-row relative phases, provided that the
reference column contains no zero entries.
However, TX intensity measurements are invariant
under an arbitrary common phase rotation of each
row and therefore cannot resolve the inter-row
phase ambiguities.

To provide complementary phase information,
we introduce RX optical diversity operators
of the form
\begin{equation}
\mathbf Q_l
=
\mathbf F
\operatorname{diag}
\left(\exp(\mathrm i\boldsymbol\psi_l)\right),
\label{eq:rx-diversity-operator}
\end{equation}
where $\mathbf F$ denotes the unitary Fourier
transform and $\boldsymbol\psi_l$ represents
the discretized phase modulation profile.
Such phase-modulated Fourier intensity
measurements have been widely employed in
optical phase retrieval~\cite{Baharlou2026,Goodman2017}.
By applying $\mathbf Q_l$ to the reference output
field $\mathbf y_1=\mathbf H\mathbf p_1$, the resulting
Fourier intensity measurements encode the inter-row
complex correlations
\begin{equation}
B_{rt}
=
Y_{r1}Y_{t1}^{*},
\label{eq:rx-relative-phase}
\end{equation}
where $r,t=1,\ldots,n$ denote spatial sampling
indices.
As established in Lemma~2 of Supplementary
Note~S2, suitable RX phase modulations enable
the recovery of inter-row relative phases,
provided that the reference column contains
no zero entries.

Thus, TX coherent probing provides intra-row
relative-phase information, whereas RX phase
diversity provides complementary inter-row
relative-phase information.
This structural complementarity motivates
the following sufficient condition for
intensity-only channel identification.

\medskip

\noindent
\textbf{Theorem 1 (Complementary intensity-only
channel identification).}
Consider an arbitrary complex optical channel
$\mathbf H\in\mathbb C^{n\times n}$.
Let
$\mathbf V_{\mathrm{full}}
=[\mathbf v_1,\ldots,\mathbf v_n]
\in\mathbb C^{n\times n}$
denote a full-rank input probe matrix, and write
$\mathbf Y_{\mathrm{full}}
=\mathbf H\mathbf V_{\mathrm{full}}$.
Assume that the reference output column of
$\mathbf Y_{\mathrm{full}}$ contains no zero
entries.
Under noiseless measurements, a suitable set
of TX coherent intensity measurements
determines the channel up to a diagonal
unitary phase ambiguity,
\begin{equation}
\widehat{\mathbf H}_{\mathrm{TX}}
=
\mathbf D_{\boldsymbol\alpha}\mathbf H,
\mathbf D_{\boldsymbol\alpha}
=
\operatorname{diag}
\left(
e^{\mathrm i\alpha_1},\ldots,
e^{\mathrm i\alpha_n}
\right).
\label{eq:tx-channel-ambiguity}
\end{equation}
Complementary RX phase-modulated Fourier
intensity measurements, with suitably
designed phase masks applied to the
reference output field, can further
resolve the relative row-phase ambiguities
$\alpha_r-\alpha_1$, $r=2,\ldots,n$.
Consequently, the joint TX/RX intensity
measurements uniquely identify
$\mathbf H$ up to a global phase, i.e.,
\begin{equation}
\widehat{\mathbf H}_{\mathrm{TX/RX}}
=
e^{\mathrm i\vartheta}\mathbf H,
\vartheta\in[0,2\pi).
\label{eq:joint-channel-identification}
\end{equation}

\medskip

The proof of Theorem~1 is provided in
Section~S2.4 of Supplement 1, where three
uniformly spaced phase shifts at one spatial position
enable recovery of inter-row complex correlations
through phase demodulation and Fourier orthogonality.

For an arbitrary complex channel without
prior structural information, complete
identification requires the input probes
to span the entire input-field space,
i.e., $\operatorname{rank}(\mathbf V_{\mathrm{full}})=n$.
However, atmospheric turbulence channels
possess an underlying physical structure,
as established in
Section~\ref{subsec:physical-channel-representation}.
All entries of the propagation operator
are jointly determined by the same sequence
of phase screens and diffraction operators,
which admits the reduced-dimensional
representation
$\mathbf H_{\mathrm{PCA}}(\boldsymbol\xi)$.
Consequently, the physical structure motivates
the use of a substantially reduced number
of independent input probes, with $K\ll n$.

Theorem~1 guides the complementary TX/RX measurement
design for the prediction task in
Eq.~\eqref{eq:optical-field-prediction}, but does not guarantee
uniqueness for the reduced-measurement configuration or
for the specific full-field astigmatic masks introduced below.

\section{Physics-Guided Channel Estimation}
\label{sec:channel-reconstruction}

Based on the reduced-dimensional physical channel
representation and the complementary intensity
measurement principle established in the preceding
section, we develop a physics-guided framework
for atmospheric turbulence channel estimation.

\begin{figure}[htbp]
    \centering
    \includegraphics[width=\linewidth]
    {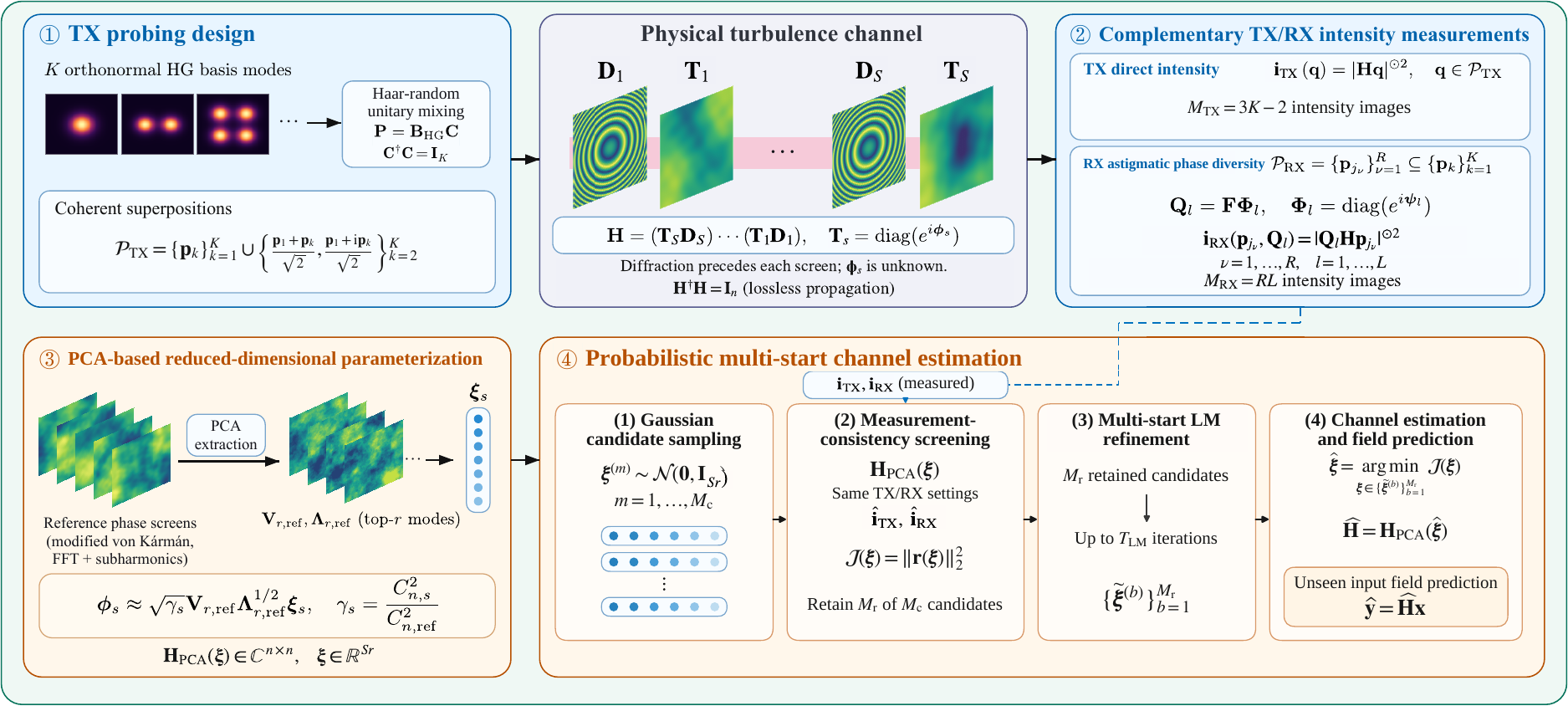}
    \caption{
    Overview of the proposed physics-guided
    atmospheric turbulence channel estimation
    framework for optical field prediction.
    (1) Haar-randomized HG-based TX probing design.
    (2) Complementary TX/RX intensity measurements
    with receiver-side astigmatic phase diversity.
    (3) PCA-based reduced-dimensional parameterization
    of turbulence phase screens.
    (4) Probabilistic multi-start channel estimation
    via measurement-consistency screening and
    LM refinement.
}
    \label{fig:system-framework}
\end{figure}

As illustrated in Fig.~\ref{fig:system-framework},
the proposed framework comprises four components:
Haar-randomized HG-based TX probing design,
complementary TX/RX intensity measurements,
PCA-based physical parameterization of the
turbulence phase screens, and probabilistic
multi-start channel estimation.
The resulting channel estimate is then used for
optical field prediction under the same turbulence
realization.
The channel is assumed to remain unchanged during
measurement acquisition and prediction.

\subsection{TX Probing Design}
\label{subsec:tx-probing-design}

Guided by the complementary channel
identification principle established in
Section~\ref{subsec:complementary-measurements},
we construct $K$ linearly independent TX probing
fields, with $K\ll n$, to exploit the underlying
physical structure of atmospheric turbulence
channels.

Orthogonal optical modes provide a natural
choice for constructing independent probing
directions.
In this work, we employ HG
modes owing to their separable Cartesian
structure and convenient optical implementation.
However, global orthogonality does not
necessarily ensure sufficient local coherent
overlap between the corresponding output
fields.
Under an instantaneous turbulence realization,
the optical energy at a given spatial position
may be concentrated in a small subset of
probing directions, resulting in weak
interference terms for relative-phase recovery.

To alleviate this issue, we introduce Haar-random
unitary mixing within the selected HG modal space,
motivated by a similar randomization principle employed
in classical wireless communications through
random multiplexing~\cite{Liu2026RandomMultiplexing}.
Let $\mathbf B_{\mathrm{HG}}\in\mathbb C^{n\times K}$
contain $K$ orthonormal HG modes, satisfying
$\mathbf B_{\mathrm{HG}}^\dagger
\mathbf B_{\mathrm{HG}}=\mathbf I_K$,
and let $\mathbf C\in\mathbb C^{K\times K}$ be a
Haar-distributed unitary matrix independent
of the turbulence channel.
The TX probing matrix is constructed as
\begin{equation}
\mathbf P=\mathbf B_{\mathrm{HG}}\mathbf C,
\qquad
\mathbf P^\dagger\mathbf P=\mathbf I_K.
\label{eq:tx-random-mixing}
\end{equation}
The mixing matrix is generated through the polar
decomposition of a complex Gaussian random
matrix~\cite{Pastur2000} and kept fixed throughout
measurement acquisition.

The unitary mixing randomizes the probing basis while
preserving its orthogonality and the selected modal
subspace. This can improve local coherent overlap
without sacrificing the independence of the base
probing fields.

Following the coherent superposition principle
underlying Theorem~1, we construct the TX
preparation set as
\begin{equation}
\begin{aligned}
\mathcal P_{\mathrm{TX}}
={}&
\{\mathbf p_k\}_{k=1}^{K}
\cup
\left\{
\frac{\mathbf p_1+\mathbf p_k}{\sqrt{2}},
\frac{\mathbf p_1+\mathrm i\mathbf p_k}{\sqrt{2}}
\right\}_{k=2}^{K},
\end{aligned}
\label{eq:tx-coherent-preparations}
\end{equation}
where the normalization factor $\sqrt{2}$ ensures
equal input optical power under the
orthonormality condition.

The corresponding TX intensity measurements
are given by
\begin{equation}
\mathbf i_{\mathrm{TX}}(\mathbf q)
=
|\mathbf H\mathbf q|^{\odot 2},
\mathbf q\in\mathcal P_{\mathrm{TX}},
\label{eq:tx-intensity-measurements}
\end{equation}
yielding a total of $3K-2$ intensity images.

These randomized coherent preparations
provide intra-row relative-phase constraints
of the received complex-field matrix
$\mathbf Y=\mathbf H\mathbf P$.
Further details of the TX probing construction
are provided in Section~S2.2 of Supplement 1.

\subsection{RX Phase Diversity Design}
\label{subsec:rx-phase-diversity}

While the TX coherent preparations provide
intra-row relative-phase constraints,
additional RX measurements are required
to provide complementary inter-row
phase information.

The single-position phase modulation
considered in the proof of Theorem~1
provides an explicit construction for
inter-row phase recovery.
However, under atmospheric turbulence,
the optical intensity at a single spatial
position may fluctuate significantly,
making such a localized phase reference
sensitive to individual channel realizations.

Motivated by this consideration,
we extend the phase modulation to the
entire optical field while retaining
the principle of uniform phase diversity.
Inspired by astigmatic phase diversity
in optical wavefront sensing~\cite{Johnson2024},
we use the conventional quadratic astigmatic transformation to construct the RX phase masks by combining
two quadratic astigmatic phase profiles:
\begin{equation}
\begin{aligned}
\psi_l(\bar x,\bar y)
&=a\left[
(\bar x^2-\bar y^2)\cos\beta_l
+2\bar x\bar y\sin\beta_l
\right],\\
\beta_l&=\frac{2\pi(l-1)}{L},
\qquad l=1,\ldots,L.
\end{aligned}
\label{eq:rx-astigmatic-phase}
\end{equation}
where $a$ controls the phase modulation strength
and $\beta_l$ denotes the astigmatic coefficient
angle. The dimensionless transverse coordinates
$\bar x$ and $\bar y$ are centered on the aperture
grid and scaled from $-1$ to $1$ along each axis.

Let
\begin{equation}
\mathcal P_{\mathrm{RX}}
=\{\mathbf p_{j_\nu}\}_{\nu=1}^{R}
\subseteq \{\mathbf p_k\}_{k=1}^{K},
\qquad R\leq K,
\label{eq:rx-probe-subset}
\end{equation}
denote the selected subset of $R$ base TX probes,
where $j_1,\ldots,j_R$ are distinct indices in
$\{1,\ldots,K\}$. Using the RX optical diversity
operators $\{\mathbf Q_l\}_{l=1}^{L}$ defined in
Eq.~\eqref{eq:rx-diversity-operator}, we apply
receiver-side phase diversity to these selected probes.
The corresponding intensity measurements are given by
\begin{equation}
\mathbf i_{\mathrm{RX}}(\mathbf p_{j_\nu},\mathbf Q_l)
=
|\mathbf Q_l\mathbf H\mathbf p_{j_\nu}|^{\odot 2},
\quad
\nu=1,\ldots,R,\quad l=1,\ldots,L.
\label{eq:rx-intensity-measurements}
\end{equation}

The resulting RX measurements introduce
additional interference information
associated with the spatial relative phases
of the received optical fields, complementing
the intra-row relative-phase constraints
provided by the TX coherent measurements.
Applying phase diversity to multiple input
probes further provides redundant spatial
measurements, which can improve the stability
of channel estimation under finite-probe
conditions.

The numbers of TX and RX intensity measurements,
and their total, are therefore given by
\begin{equation}
M_{\mathrm{TX}}=3K-2,\qquad
M_{\mathrm{RX}}=RL,\qquad
M_{\mathrm{meas}}=M_{\mathrm{TX}}+M_{\mathrm{RX}}
=3K-2+RL,
\label{eq:total-measurements}
\end{equation}
where $M_{\mathrm{meas}}$ counts intensity images rather than individual spatial samples.

\subsection{Probabilistic Multi-Start Channel Estimation}
\label{subsec:probabilistic-reconstruction}

Despite the reduced-dimensional physical
parameterization and complementary intensity
measurements, atmospheric turbulence channel
estimation remains a nonlinear and nonconvex
inverse problem. In particular, the nonlinear
mapping from the physical coefficients to the
intensity measurements may admit multiple exact
or approximately measurement-consistent solutions.
Moreover, the discrepancy between the full
turbulence channel and its truncated PCA
representation further complicates the
inverse problem.

Multi-start optimization strategies are commonly
employed to mitigate the sensitivity of nonconvex
optimization to initialization
~\cite{rinnooykan1987stochastic}.
Under the independent Gaussian phase-screen model,
we generate $M_{\mathrm c}$ independent candidate
initializations by sampling from the Gaussian
prior distribution as
\begin{equation}
\boldsymbol\xi^{(m)}
\overset{\mathrm{i.i.d.}}{\sim}
\mathcal N(\mathbf 0,\mathbf I_{Sr}),
\qquad m=1,\ldots,M_{\mathrm c}.
\label{eq:candidate-generation}
\end{equation}
The known turbulence strength $C_{n,s}^2$ is incorporated through
the layer-dependent scaling factors in
Eq.~\eqref{eq:pca-phase-representation}.

Let $\mathbf i_{\mathrm{TX}}$ and $\mathbf i_{\mathrm{RX}}$
denote the stacked measured intensity vectors of the two branches.
For a given $\boldsymbol\xi$, let $\widehat{\mathbf i}_{\mathrm{TX}}$
and $\widehat{\mathbf i}_{\mathrm{RX}}$ denote the corresponding
predictions obtained from $\mathbf H_{\mathrm{PCA}}(\boldsymbol\xi)$.
To evaluate measurement consistency, we define the
branch-wise normalized intensity objective as
\begin{equation}
\mathcal J(\boldsymbol\xi)
=
w_{\mathrm{TX}}
\frac{\|\widehat{\mathbf i}_{\mathrm{TX}}-\mathbf i_{\mathrm{TX}}\|_2^2}
{\|\mathbf i_{\mathrm{TX}}\|_2^2}
+
w_{\mathrm{RX}}
\frac{\|\widehat{\mathbf i}_{\mathrm{RX}}-\mathbf i_{\mathrm{RX}}\|_2^2}
{\|\mathbf i_{\mathrm{RX}}\|_2^2}.
\label{eq:joint-intensity-objective}
\end{equation}
The weights $w_{\mathrm{TX}}$ and $w_{\mathrm{RX}}$
balance the contributions of the two branches
according to their respective numbers of intensity
measurements:
\begin{equation}
w_{\mathrm{TX}}
=
\frac{M_{\mathrm{TX}}}{M_{\mathrm{meas}}},
\qquad
w_{\mathrm{RX}}
=
\frac{M_{\mathrm{RX}}}{M_{\mathrm{meas}}},
\label{eq:measurement-weights}
\end{equation}
where $M_{\mathrm{TX}}$, $M_{\mathrm{RX}}$, and
$M_{\mathrm{meas}}$ are given by
Eq.~\eqref{eq:total-measurements}.
When RX measurements are absent, the RX term is
omitted and $w_{\mathrm{TX}}=1$.

The $M_{\mathrm r}$ candidates with the
smallest initial objective values are
independently refined using the
Levenberg--Marquardt (LM) method for up to
$T_{\mathrm{LM}}$ iterations.
Let $\widetilde{\boldsymbol\xi}^{(b)}$
denote the refined coefficient vector
of the $b$-th candidate.
The final coefficient and channel estimates
are obtained as
\begin{equation}
\widehat{\boldsymbol\xi}
=
\underset{
\boldsymbol\xi\in
\{\widetilde{\boldsymbol\xi}^{(b)}\}_{b=1}^{M_{\mathrm r}}
}{\arg\min}
\mathcal J(\boldsymbol\xi),
\qquad
\widehat{\mathbf H}
=\mathbf H_{\mathrm{PCA}}(\widehat{\boldsymbol\xi}).
\label{eq:final-parameter-selection}
\end{equation}

The predictive accuracy is evaluated using
unseen input fields under the same turbulence
realization, according to
Eq.~\eqref{eq:optical-field-prediction}.

The LM formulation and estimation algorithm
are detailed in Section~S2.3 of Supplement 1.
In the representative example in Fig.~S5 of Supplement 1,
the candidate
initially ranked seventh attains the lowest final objective
among the ten retained candidates.

\section{Results and Discussion}

\noindent\textbf{Performance metrics.}
To evaluate optical field prediction, the output
vectors in Eqs.~\eqref{eq:channel-model} and
\eqref{eq:optical-field-prediction} are reshaped
into sampled fields
$\mathbf U_{\mathrm{out}},
\widehat{\mathbf U}_{\mathrm{out}}
\in\mathbb C^{N_x\times N_x}$,
where $n=N_x^2$.
Similarly, the input field satisfies
$\mathbf x=\operatorname{vec}(\mathbf U_{\mathrm{in}})$.
Based on the Hilbert--Schmidt inner product
~\cite{NielsenChuang2010,PhotonicProcessors2024},
the complex-field fidelity is defined as
the squared normalized overlap between the
true and predicted optical fields:
\begin{equation}
F_{\mathrm{field}}
=
\frac{
\left|
\operatorname{Tr}
(\mathbf U_{\mathrm{out}}^\dagger
\widehat{\mathbf U}_{\mathrm{out}})
\right|^2
}{
\|\mathbf U_{\mathrm{out}}\|_F^2
\|\widehat{\mathbf U}_{\mathrm{out}}\|_F^2
}.
\label{eq:output-field-fidelity}
\end{equation}
This metric is invariant to a global phase.
Similarly, the amplitude fidelity is defined as
the squared normalized overlap between the
corresponding amplitude distributions
~\cite{PhotonicProcessors2024,UnitaryTransmission2025}:
\begin{equation}
F_{\mathrm{amp}}
=
\frac{
\left[
\operatorname{Tr}
\left(
|\mathbf U_{\mathrm{out}}|^{\mathsf T}
|\widehat{\mathbf U}_{\mathrm{out}}|
\right)
\right]^2
}{
\|\mathbf U_{\mathrm{out}}\|_F^2
\|\widehat{\mathbf U}_{\mathrm{out}}\|_F^2
},
\label{eq:output-amplitude-fidelity}
\end{equation}
where $|\cdot|$ denotes the element-wise modulus.
For brevity, let $\mathbf U=\mathbf U_{\mathrm{out}}$
and $\widehat{\mathbf U}=\widehat{\mathbf U}_{\mathrm{out}}$.
By the triangle and Cauchy--Schwarz inequalities~\cite{GarciaHorn2023},
\begin{equation}
\begin{aligned}
\left|\operatorname{Tr}
(\mathbf U^\dagger\widehat{\mathbf U})\right|
&\leq
\operatorname{Tr}
(|\mathbf U|^{\mathsf T}|\widehat{\mathbf U}|)\leq
\|\mathbf U\|_F\|\widehat{\mathbf U}\|_F.
\end{aligned}
\end{equation}
Consequently,
\begin{equation}
0\leq F_{\mathrm{field}}
\leq F_{\mathrm{amp}}\leq 1.
\label{eq:fidelity-inequality}
\end{equation}

Under lossless propagation~\cite{Klug2023Robust},
$\mathbf H^\dagger\mathbf H
=
\widehat{\mathbf H}^\dagger\widehat{\mathbf H}
=\mathbf I_n$.
For unit-power input fields
($\|\mathbf x\|_2^2=1$),
Eqs.~\eqref{eq:output-field-fidelity} and
\eqref{eq:output-amplitude-fidelity}
reduce to
\begin{equation}
\begin{aligned}
F_{\mathrm{field}}
&=
\left|
\mathbf x^\dagger\mathbf H^\dagger
\widehat{\mathbf H}\mathbf x
\right|^2,\\
F_{\mathrm{amp}}
&=
\left[
|\mathbf H\mathbf x|^{\mathsf T}
|\widehat{\mathbf H}\mathbf x|
\right]^2.
\end{aligned}
\label{eq:unitary-output-field-fidelity}
\end{equation}

\noindent\textbf{Simulation setup.}
The numerical simulations consider a 2-km
free-space optical link at
$\lambda=1550~\mathrm{nm}$, with a
$384\times384$ transverse grid and a sampling
interval of $\Delta x=2.5~\mathrm{mm}$.
Following the split-step propagation framework
~\cite{Andrews2005,Schmidt2010},
atmospheric turbulence is modeled using
$S=100$ phase screens spaced by $20~\mathrm{m}$,
with inner and outer scales of
$l_0=5~\mu\mathrm{m}$ and $L_0=20~\mathrm{m}$,
respectively.
The reference phase screens are synthesized
using the FFT on a $1536\times1536$ parent
grid with three subharmonic levels
~\cite{Lane1992,Schmidt2010}.

Based on the phase structure function comparisons
in Fig.~S1 of Supplement 1, we retain $r=64$
PCA modes per phase screen as a compromise
between statistical accuracy and computational
complexity. The reference channels are generated
using full-resolution phase screens, whereas
channel estimation employs the truncated PCA
representation, thereby accounting for model
mismatch due to PCA truncation.
This reduces the number of real-valued physical
parameters from $100\times384^2$ to
$100\times64=6400$, a 2304-fold reduction.
In comparison, the full propagation operator
contains $384^4$ complex entries.

The reference PCA matrices
$\mathbf V_{r,\mathrm{ref}}$ and
$\boldsymbol\Lambda_{r,\mathrm{ref}}$
are computed once from 8192 reference phase screens at
$C_{n,\mathrm{ref}}^2
=10^{-13}~\mathrm{m}^{-2/3}$
and reused across turbulence strengths
according to
Eqs.~\eqref{eq:covariance-scaling}
and \eqref{eq:pca-phase-representation}.
Their construction and the numerical
validation of covariance scaling are
detailed in Supplementary Note~S1 of
Supplement 1.

Unless otherwise specified, $K=9$, $R=1$,
and $L=3$, with $\mathbf p_1$ selected for
RX phase diversity ($j_1=1$), yielding 25 TX
and 3 RX intensity images per channel
realization ($M_{\mathrm{meas}}=28$).
The multi-start estimation uses
$M_{\mathrm c}=100$ initial candidates,
$M_{\mathrm r}=10$ retained candidates,
and a maximum of $T_{\mathrm{LM}}=600$
LM iterations per retained candidate.
The LM damping parameter is initialized at $\mu_0=10^{-3}$.
Figure~S4 of Supplement 1 illustrates the three RX
masks for $a=2$.
The turbulence strength ranges from
$C_n^2=10^{-15}$ to
$10^{-13}~\mathrm{m}^{-2/3}$
~\cite{ITU1814_2025}.
LG modes with a common waist radius of
$w_0=18~\mathrm{mm}$, not used for channel
estimation, are employed as test input fields.

\subsection{Output Fidelity for Scalar and Vector LG Beams}

\begin{figure*}[htbp]
    \centering
    \includegraphics[width=0.8\textwidth]
    {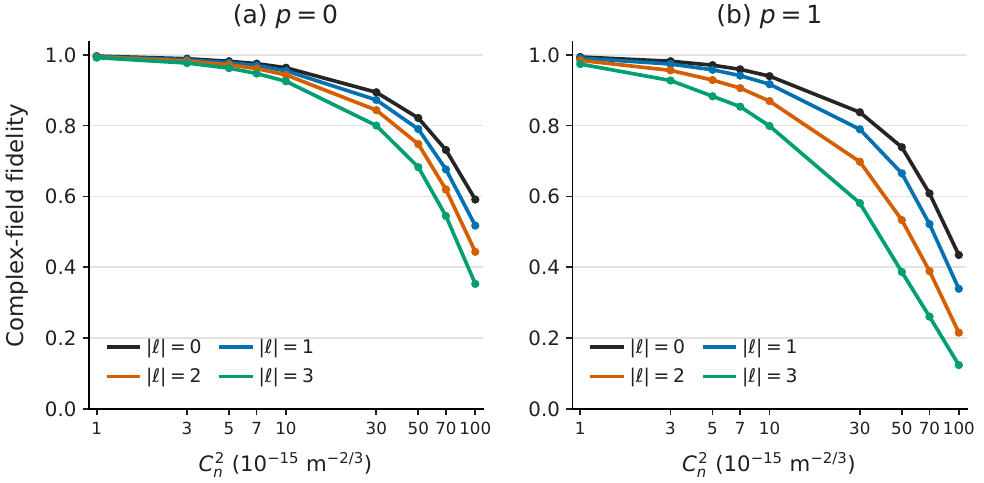}
    \caption{Complex-field fidelity versus turbulence strength
    $C_n^2$ for scalar LG modes with $p=0,1$ and
    $|\ell|=0,1,2,3$.}
    \label{fig:LG_complex_fidelity}
\end{figure*}

\begin{figure*}[htbp]
    \centering
    \includegraphics[width=0.8\textwidth]
    {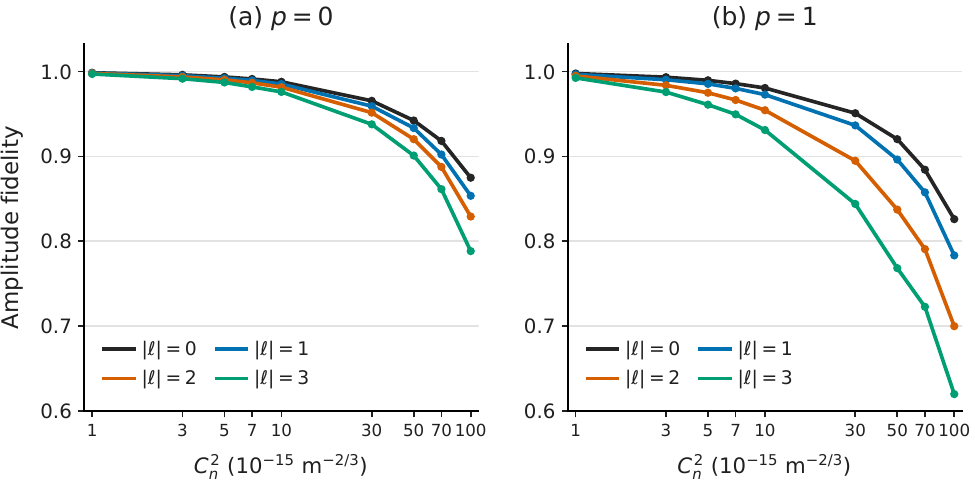}
    \caption{Amplitude fidelity versus turbulence strength
    $C_n^2$ for scalar LG modes with $p=0,1$ and
    $|\ell|=0,1,2,3$.}
    \label{fig:LG_amplitude_fidelity}
\end{figure*}

\noindent \textbf{Scalar LG beams.}
Owing to the statistical symmetry between LG modes
with opposite azimuthal indices under isotropic
atmospheric turbulence, we characterize the prediction
performance in terms of the absolute azimuthal index
$|\ell|$.
Figures~\ref{fig:LG_complex_fidelity} and
\ref{fig:LG_amplitude_fidelity} show the complex-field
and amplitude fidelities, respectively, for scalar
LG modes with radial indices $p=0,1$ and
$|\ell|=0,1,2,3$.
At each turbulence strength, the reported fidelities
are averaged over 20 independent turbulence realizations.

The complex-field fidelity generally decreases with
increasing turbulence strength, with more pronounced
degradation for higher-order LG modes, particularly
for $p=1$ and larger $|\ell|$.
In contrast, the amplitude fidelity decreases more
gradually and remains relatively high across the
considered turbulence conditions.
While the ordering of the two fidelities follows
from Eq.~\eqref{eq:fidelity-inequality},
the gap between them reflects residual spatial
phase errors.
This behavior can be partly attributed to the
intensity-based measurement scheme, in which the
measured intensities directly constrain the amplitude
distributions of the probe outputs, whereas phase
information is inferred indirectly through TX coherent
probing and RX phase diversity.
Representative amplitude and phase distributions
are provided in Figs.~S7 and S8 of Supplement 1.

\noindent\textbf{Vector LG beams.}
We further evaluate the estimated channel using
vector LG beams formed by the coherent superposition
of two scalar LG modes with opposite azimuthal
indices and orthogonal circular polarizations,
exhibiting nonseparability between spatial and
polarization degrees of freedom
~\cite{Zhu2021Vector}.
Let $u_0^{\pm\ell}$ denote the unit-power scalar
LG modes with radial index $p=0$, and let
$\mathbf e_R$ and $\mathbf e_L$ denote the right-
and left-circular polarization basis vectors,
respectively.
The input vector field is defined as
\begin{equation}
\mathbf U_{\mathrm{in}}^{(\ell)}
=
\frac{1}{\sqrt{2}}
\left(
u_{0}^{+\ell}\mathbf e_R
+
u_{0}^{-\ell}\mathbf e_L
\right),
\qquad \ell=1,2,3.
\end{equation}

Let $\mathbf u_0^{\pm\ell}\in\mathbb C^n$ denote
the corresponding vectorized scalar fields, and
let $\otimes$ denote the Kronecker product.
In the circular polarization basis, the input
vector field can be expressed as
\begin{equation}
\begin{aligned}
\mathbf x_{\mathrm{vec}}^{(\ell)}
&=
\frac{1}{\sqrt{2}}
\left(
\mathbf e_R\otimes\mathbf u_0^{+\ell}
+
\mathbf e_L\otimes\mathbf u_0^{-\ell}
\right)=
\frac{1}{\sqrt{2}}
\begin{bmatrix}
\mathbf u_0^{+\ell}\\
\mathbf u_0^{-\ell}
\end{bmatrix}
\in\mathbb C^{2n}.
\end{aligned}
\label{eq:vector-lg-input}
\end{equation}

Under the assumed polarization-independent turbulence
channel, the same spatial propagation operator acts
on both polarization components.
The corresponding vector-field propagation operator
$\mathbf H_{\mathrm{vec}}\in\mathbb C^{2n\times 2n}$
is given by
\begin{equation}
\mathbf H_{\mathrm{vec}}
=
\mathbf I_2\otimes\mathbf H
=
\begin{bmatrix}
\mathbf H & \mathbf 0\\
\mathbf 0 & \mathbf H
\end{bmatrix}.
\label{eq:vector-channel}
\end{equation}
Let $\mathbf y_{\mathrm{vec}}^{(\ell)}$ and
$\widehat{\mathbf y}_{\mathrm{vec}}^{(\ell)}$
denote the true and predicted output fields,
respectively, in the circular polarization basis.
Then,
\begin{equation}
\begin{aligned}
\mathbf y_{\mathrm{vec}}^{(\ell)}
&=
(\mathbf I_2\otimes\mathbf H)
\mathbf x_{\mathrm{vec}}^{(\ell)}
=
\frac{1}{\sqrt{2}}
\begin{bmatrix}
\mathbf H\mathbf u_{0}^{+\ell}\\
\mathbf H\mathbf u_{0}^{-\ell}
\end{bmatrix},\\
\widehat{\mathbf y}_{\mathrm{vec}}^{(\ell)}
&=
(\mathbf I_2\otimes\widehat{\mathbf H})
\mathbf x_{\mathrm{vec}}^{(\ell)}
=
\frac{1}{\sqrt{2}}
\begin{bmatrix}
\widehat{\mathbf H}\mathbf u_{0}^{+\ell}\\
\widehat{\mathbf H}\mathbf u_{0}^{-\ell}
\end{bmatrix}.
\end{aligned}
\label{eq:vector-lg-output}
\end{equation}

Although the two circular polarization components
propagate independently, their coherent superposition
determines the local polarization state.
Let $\mathbf e_x$ and $\mathbf e_y$ denote the
Cartesian polarization basis vectors.
The circular polarization basis vectors are
expressed as
\begin{equation}
\mathbf e_R=
\frac{\mathbf e_x-\mathrm i\mathbf e_y}{\sqrt{2}},
\qquad
\mathbf e_L=
\frac{\mathbf e_x+\mathrm i\mathbf e_y}{\sqrt{2}}.
\end{equation}
Let $\mathbf y_{xy}^{(\ell)}$ denote the output
field in the Cartesian polarization basis.
By substituting the above basis vectors into
the coherent superposition of the two output
polarization components, we obtain
\begin{equation}
\mathbf y_{xy}^{(\ell)}
=
\frac{1}{2}
\begin{bmatrix}
\mathbf H(\mathbf u_0^{+\ell}
+\mathbf u_0^{-\ell})\\
\mathrm i\mathbf H(\mathbf u_0^{-\ell}
-\mathbf u_0^{+\ell})
\end{bmatrix}.
\label{eq:vector-lg-cartesian-output}
\end{equation}
The predicted Cartesian field is obtained
analogously by replacing $\mathbf H$ with
$\widehat{\mathbf H}$.
The combined effects of diffraction and
turbulence-induced phase modulation can alter
the local amplitude ratio and relative phase
between the two circular polarization components,
thereby modifying the spatial polarization
structure.

The joint complex-field fidelity
$F_{\mathrm{PO}}^{(\ell)}$ is defined as
\begin{equation}
F_{\mathrm{PO}}^{(\ell)}
=
\frac{
\left|
(\mathbf y_{\mathrm{vec}}^{(\ell)})^\dagger
\widehat{\mathbf y}_{\mathrm{vec}}^{(\ell)}
\right|^2
}{
\|\mathbf y_{\mathrm{vec}}^{(\ell)}\|_2^2
\|\widehat{\mathbf y}_{\mathrm{vec}}^{(\ell)}\|_2^2
},
\label{eq:vector-lg-fidelity}
\end{equation}
which is the vector form of
Eq.~\eqref{eq:output-field-fidelity},
accounting for the spatial complex amplitudes
of both polarization components and their
relative phase.
The joint fidelity is invariant under unitary
transformations of the polarization basis.

\begin{figure*}[htbp]
    \centering
    \includegraphics[width=0.7\textwidth]
    {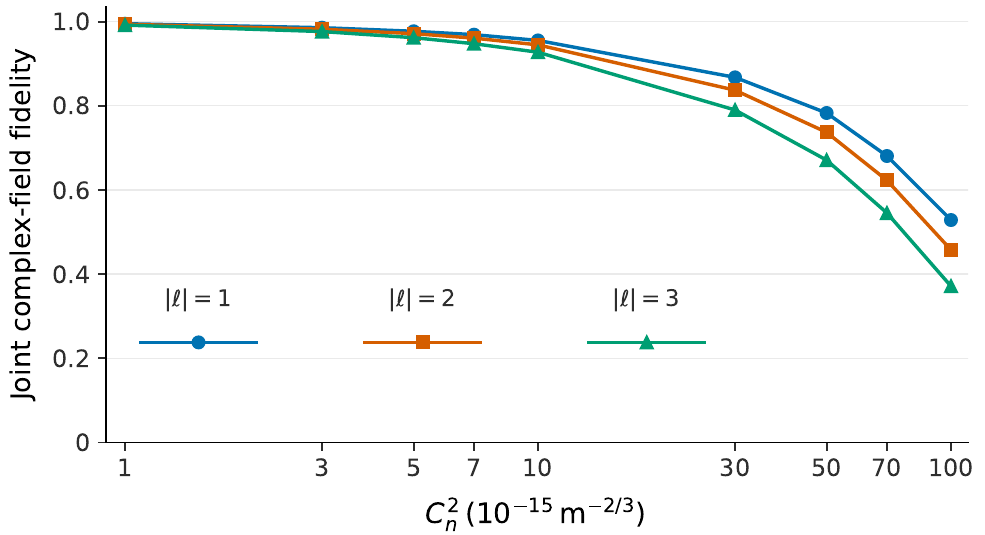}
    \caption{Joint complex-field fidelity versus turbulence
    strength $C_n^2$ for vector LG beams formed by the
    coherent superposition of LG modes with opposite
    azimuthal indices and orthogonal circular polarizations,
    for $|\ell|=1,2,3$. }
    \label{fig:PO_joint_field_fidelity}
\end{figure*}

Figure~\ref{fig:PO_joint_field_fidelity} shows that
the joint complex-field fidelity decreases with
increasing turbulence strength, with higher
azimuthal orders generally exhibiting lower fidelity.
The observed trend is comparable to that of scalar
LG modes with the same $|\ell|$ and $p=0$,
demonstrating the applicability of the estimated
spatial channel to polarization-structured vector
LG beams under polarization-independent propagation.
Representative output intensity distributions and
local polarization ellipses for varying turbulence
strengths and azimuthal orders are provided in
Figs.~S9 and S10 of Supplement 1, respectively.

\section{Conclusion}

In this work, we have developed a physics-guided
framework for atmospheric turbulence channel
estimation from intensity-only measurements.
By exploiting the intrinsic spatial correlations
and covariance scaling properties of atmospheric
turbulence phase screens, the proposed framework
reduces the number of unknown physical parameters
from $100\times384^2$ to 6400, a 2304-fold reduction,
while retaining the full spatial dimensionality
of the optical propagation operator.
The effectiveness of the reduced-dimensional
representation is validated through phase
structure function comparisons.
The theoretical analysis establishes the
structural complementarity between TX coherent
probing and RX phase diversity in resolving
intra-row and inter-row relative-phase ambiguities,
respectively.

Numerical simulations of a 2-km atmospheric
propagation link demonstrate that, using only
28 intensity images (25 TX and 3 RX), the
estimated channel enables complex-field
prediction for previously unseen scalar and
vector LG beams over a broad range of turbulence
strengths from $C_n^2=10^{-15}$ to
$10^{-13}\,\mathrm{m}^{-2/3}$.
Under weak turbulence
($C_n^2=10^{-15}\,\mathrm{m}^{-2/3}$),
the mean complex-field fidelities of the considered
scalar and vector LG modes are close to unity.
Even at $C_n^2=10^{-13}\,\mathrm{m}^{-2/3}$,
the mean amplitude fidelities of scalar LG modes
remain approximately between 0.62 and 0.88.
The comparable prediction performance of scalar
and vector LG beams demonstrates the applicability
of the same estimated spatial channel to different
spatial modes and polarization structures under
polarization-independent propagation.

Unlike conventional input-specific wavefront
estimation, the proposed framework provides
a reusable estimate of the atmospheric
propagation operator.
Nevertheless, estimation errors in individual
phase screens may accumulate along the
propagation path, particularly under strong
turbulence and long-distance propagation.
Future work could incorporate additional
optical probing and intensity measurements
at intermediate propagation planes to provide
segment-wise constraints and mitigate error
accumulation.
This operator-based approach offers a route
toward structured-light communication, imaging,
and sensing, as well as the characterization
of spatial-mode transformations in free-space
quantum communication systems.

\begin{backmatter}

\bmsection{Funding}
National Natural Science Foundation of China
(61871347);
Natural Science Foundation of Zhejiang Province
(LQN25F010019).

\bmsection{Disclosures}
The authors declare no conflicts of interest.

\bmsection{Data availability}
Data underlying the results presented in this paper
are available from the corresponding author upon
reasonable request.

\bmsection{Supplemental document}
See Supplement 1 for supporting content.

\end{backmatter}

\clearpage
\newgeometry{margin=2.3cm}
\pagestyle{plain}
\pdfbookmark[0]{Supplement 1}{supplement-start}
\setlength{\baselineskip}{13.6pt}
\setcounter{section}{0}
\renewcommand{\theHsection}{supp.\arabic{section}}
\setcounter{subsection}{0}
\renewcommand{\theHsubsection}{supp.\arabic{subsection}}
\setcounter{equation}{0}
\renewcommand{\theHequation}{supp.\arabic{equation}}
\setcounter{figure}{0}
\renewcommand{\theHfigure}{supp.\arabic{figure}}
\setcounter{table}{0}
\renewcommand{\theHtable}{supp.\arabic{table}}
\setlength{\parindent}{2em}
\setlength{\parskip}{0.2em}
\setlength{\emergencystretch}{3em}

\newcommand{\suppMathE}{\mathbb E}
\newcommand{\suppMathR}{\mathbb R}
\newcommand{\suppMathC}{\mathbb C}
\newcommand{\suppMathnorm}[1]{\left\lVert#1\right\rVert}
\newcommand{\suppMathCn}{C_n^2}
\newcommand{\suppMathCnref}{C_{n,\mathrm{ref}}^2}
\newcommand{\suppnote}[2]{%
  \refstepcounter{section}%
  \setcounter{subsection}{0}%
  \section*{Supplementary Note S\arabic{section}. #1}%
  \phantomsection\addcontentsline{toc}{section}%
    {Supplementary Note S\arabic{section}. #1}%
  \label{#2}%
}
\renewcommand{\thesection}{S\arabic{section}}
\renewcommand{\thesubsection}{\thesection.\arabic{subsection}}
\renewcommand{\theequation}{S\arabic{equation}}
\renewcommand{\thefigure}{S\arabic{figure}}
\renewcommand{\thetable}{S\arabic{table}}
\renewcommand{\thepage}{\arabic{page}}
\renewcommand{\figurename}{Figure}
\renewcommand{\tablename}{Table}

\captionsetup[figure]{name=Fig.,labelsep=period}
\renewcommand{\thefigure}{S\arabic{figure}}
\providecommand{\JournalTitle}[1]{#1}

\begin{center}

{\Large\bfseries Supplement 1 for}
\par\vspace{1em}

{\LARGE\bfseries
Optical field prediction via physics-guided
intensity-only atmospheric turbulence channel estimation
}
\par\vspace{1.5em}

{\large
Maoke Miao\textsuperscript{1*},
Jingnan Cao\textsuperscript{2},
Keyu Huang\textsuperscript{3},
Xinyu Zhang\textsuperscript{4},
and Xiao-Yu Chen\textsuperscript{5}
}

\end{center}

\begin{flushleft}
\small

\textsuperscript{1}
Foundation Science Education Center,
Hangzhou City University,
Hangzhou 310015, China

\par\vspace{0.5em}

\textsuperscript{2}
TechX Academy, Shenzhen Polytechnic University, Shenzhen 518000, China

\par\vspace{0.5em}

\textsuperscript{3}
School of Computer and Computing Science,
Hangzhou City University,
Hangzhou 310015, China

\par\vspace{0.5em}

\textsuperscript{4}
Department of Communications and Networking,
Aalto University,
Espoo 02150, Finland

\par\vspace{0.8em}

\textsuperscript{5}
School of Information and Electrical Engineering,
Hangzhou City University,
Hangzhou 310015, China

\par\vspace{0.5em}
*Corresponding author:
\texttt{miaomk@hzcu.edu.cn}

\end{flushleft}
\suppnote{Low-Dimensional Approximation of Atmospheric Turbulence Phase Screens}{suppS1}
Optical wave propagation through atmospheric turbulence is commonly modeled using the split-step Fourier method, in which free-space diffraction and random phase modulation are applied alternately along the propagation path. While free-space diffraction is determined by the known propagation conditions, the stochastic effects of atmospheric turbulence are represented by a sequence of random phase screens. Consequently, characterizing the complete turbulence channel $\mathbf{H}$ primarily requires estimating the phase distortions introduced by these screens. However, directly representing each phase screen at every spatial sampling point leads to a high-dimensional parameter space, making channel estimation extremely challenging when only intensity measurements are available. We find that, owing to their inherent spatial correlations, the dominant fluctuations of atmospheric turbulence phase screens can be captured by a substantially reduced set of physical parameters through principal component analysis (PCA) of the phase-screen covariance matrix. In this note, we establish the statistical foundations of this low-dimensional representation, derive its scaling relationship with turbulence strength, and numerically validate its ability to preserve the spatial statistical properties of the original high-dimensional phase screens through comparisons of their phase structure functions.

\paragraph{Notation.}
Throughout this supplement,
$(\cdot)^{\mathsf T}$, $(\cdot)^\dagger$, and
$(\cdot)^*$ denote the transpose, Hermitian
transpose, and complex conjugate;
$\operatorname{Re}(\cdot)$, $\operatorname{Im}(\cdot)$,
and $\arg(\cdot)$ denote the real part, imaginary
part, and complex argument; and $\mathrm i$ is the
imaginary unit.
$\|\cdot\|_2$ and $\|\cdot\|_F$ denote the Euclidean
and Frobenius norms, and $|\cdot|^{\odot 2}$ denotes
the element-wise squared modulus.
$\operatorname{vec}(\cdot)$,
$\operatorname{diag}(\cdot)$,
$\operatorname{Tr}(\cdot)$, and
$\operatorname{rank}(\cdot)$ denote vectorization,
the diagonal matrix formed from a vector, the trace,
and the rank. $\mathbf I_n$ is the $n\times n$
identity matrix and $\mathbf 0$ is the zero vector
or matrix of appropriate size.
$\mathbb E[\cdot]$ denotes the expectation,
$\mathcal N(\boldsymbol\mu,\boldsymbol\Sigma)$ the
Gaussian distribution with mean $\boldsymbol\mu$ and
covariance $\boldsymbol\Sigma$, and $\delta_{qq'}$
the Kronecker delta.
$\mathbb R$ and $\mathbb C$ denote the real and
complex fields. TX and RX abbreviate transmitter-side
and receiver-side, respectively. The number of spatial samples
is $n=N_x^2$ on the square grid used here.
For the rectangular grid in Supplementary Note~\ref{suppS1},
$d=N_xN_y$ reduces to $n$ when $N_y=N_x$.

\subsection{Numerical Generation of Atmospheric Turbulence Phase Screens}
\label{app:optical-spectrum}

Let $\delta n(\boldsymbol\rho,z)$ denote random refractive index fluctuations,
where $\boldsymbol\rho=(x,y)$ is the transverse coordinate and $z$ denotes
the propagation direction. Under the thin phase screen approximation, the cumulative phase shift over a propagation layer of thickness $\Delta z$ can be
represented by  \cite{supp-AndrewsPhillips2005,supp-Schmidt2010}
\begin{equation}
\label{eq1}
\phi(\boldsymbol{\rho})=k_0 \int_z^{z+\Delta z} \delta n\left(\boldsymbol{\rho}, z^{\prime}\right) \mathrm{d} z^{\prime},
\end{equation}
where $k_0=2\pi/\lambda$ and $\lambda$ is the optical wavelength. The  statistics of the phase perturbation are commonly modeled by the
Kolmogorov spectrum  or its   extensions.
In this work, phase screen synthesis is based on a modified von K\'arm\'an
spectrum, which regularizes the low spatial frequency behavior through the
outer scale and suppresses high frequency components through the inner scale
\cite{supp-AndrewsPhillips2005,supp-Schmidt2010}. The corresponding phase power spectral density is given by \cite{supp-Lohani2020}
\begin{equation}
\Phi_\phi(f)
=0.023\,r_0^{-5/3}
\frac{\exp[-(f/f_m)^2]}{(f^2+f_0^2)^{11/6}},
\qquad
f_0=\frac{1}{L_0},\quad
f_m=\frac{5.92}{2\pi l_0},
\label{eq:appA-von-karman-spectrum}
\end{equation}
where $f=\sqrt{f_x^2+f_y^2}$, and $L_0, l_0$  are the outer and inner scales, respectively. For a
homogeneous layer, the Fried coherence length satisfies
$r_0^{-5/3}=0.423\,k_0^2\suppMathCn\,\Delta z$
\cite{supp-Schmidt2010,supp-Fried1966}. It can be seen from Eq.~\eqref{eq:appA-von-karman-spectrum} that the phase
power spectrum is proportional to the refractive-index structure parameter
$\suppMathCn$. We note this important property allows phase screens at
different turbulence strengths $C_n^2$ to be generated
by rescaling a reference phase screen at
$C_{n,\mathrm{ref}}^2$ by a factor of
$\sqrt{C_n^2/C_{n,\mathrm{ref}}^2}$,
while preserving the underlying spatial statistics.

Random phase screens are generated using Fourier
transformation based on the modified von K\'arm\'an
spectrum \cite{supp-Schmidt2010}, which is expressed as
\begin{equation}
\phi_{\mathrm F}(\boldsymbol\rho)
=
\operatorname{Re}\left\{
\sum_{j,k}
\sqrt{\Phi_\phi(f_{jk})\Delta f_x\Delta f_y}\,
\zeta_{jk}
e^{\mathrm i2\pi\boldsymbol f_{jk}\cdot\boldsymbol\rho}
\right\},
\label{eq:appA-FFT-generation}
\end{equation}
where $\boldsymbol f_{jk}=(j\Delta f_x,k\Delta f_y)$,
$f_{jk}=|\boldsymbol f_{jk}|$,
and $\zeta_{jk}$ are complex Gaussian random
coefficients with independent standard normal
real and imaginary parts.
The frequency intervals are
$\Delta f_x=1/L_x$ and $\Delta f_y=1/L_y$,
where $L_x$ and $L_y$ denote the dimensions
of the computational window.

To compensate for insufficient low-frequency
sampling, the subharmonic method is usually employed
\cite{supp-Schmidt2010,supp-Lane1992,supp-Peters2025}.
For three subharmonic levels, the correction is
\begin{equation}
\phi_{\mathrm{SH}}(\boldsymbol\rho)
=
\operatorname{Re}\left\{
\sum_{b=1}^{3}
\sum_{\substack{n,m=-1\\(n,m)\ne(0,0)}}^{1}
c_{nm}^{(b)}
e^{\mathrm i\boldsymbol\kappa_{nm}^{(b)}
\cdot\boldsymbol\rho}
\right\},
\label{eq:appA-subharmonic}
\end{equation}
where
$\boldsymbol\kappa_{nm}^{(b)}
=2\pi(n/(3^bL_x),m/(3^bL_y))$, and $c_{nm}^{(b)}$ are zero-mean complex Gaussian
coefficients whose variances are determined
by the phase power spectral density
\cite{supp-Peters2025}
\begin{equation}
\mathbb E\left[|c_{nm}^{(b)}|^2\right]
=
\Phi_\phi(f_{nm}^{(b)})
\Delta f_x^{(b)}\Delta f_y^{(b)},
\label{eq:appA-subharmonic-variance}
\end{equation}
where
$f_{nm}^{(b)}=|\boldsymbol\kappa_{nm}^{(b)}|/(2\pi)$,
$\Delta f_x^{(b)}=1/(3^bL_x)$, and
$\Delta f_y^{(b)}=1/(3^bL_y)$. 

\indent Hence, combining  \eqref{eq:appA-FFT-generation}
and \eqref{eq:appA-subharmonic},
the resulting turbulence phase screen is given by
\begin{equation}
{
\phi(\boldsymbol\rho)
=
\phi_{\mathrm F}(\boldsymbol\rho)
+
\phi_{\mathrm{SH}}(\boldsymbol\rho).
}
\label{eq:appA-total-phase-screen}
\end{equation}

\subsection{PCA-Based Low-Dimensional Representation of Phase Screens}
\label{app:optical-covariance}

Let $d=N_xN_y$ and vectorize the real-valued
target phase screen as $\boldsymbol\phi\in\suppMathR^d$.
As shown in Eqs.~\eqref{eq:appA-FFT-generation}
and \eqref{eq:appA-subharmonic},
both Fourier synthesis and subharmonic compensation
are linear in their underlying real Gaussian
random variables. The generated phase screen can thus be expressed
as a linear transformation of a standard Gaussian
random vector
\begin{equation}
\boldsymbol\phi(\suppMathCn)
=
\mathbf A(\suppMathCn)\boldsymbol\eta,
\qquad
\boldsymbol\eta\sim
\mathcal N(\mathbf0_d,\mathbf I_d),
\label{eq:appA-linear-generation}
\end{equation}
where $\boldsymbol\eta\in\suppMathR^d$ is a standard
Gaussian random vector and
$\mathbf A(\suppMathCn)\in\suppMathR^{d\times d}$ is a
deterministic covariance factor characterizing
the phase statistics of Fourier synthesis
and subharmonic compensation.
Since a linear transformation of a Gaussian
random vector remains Gaussian, the resulting
phase screen follows
\begin{equation}
{
\boldsymbol\phi\sim
\mathcal N(\mathbf0_d,\mathbf C_\phi),
\qquad
\mathbf C_\phi
=\mathbf A\mathbf A^{\mathsf T}
\in\suppMathR^{d\times d}.
}
\label{eq:appA-covariance}
\end{equation}

According to Eqs.~(\ref{eq:appA-FFT-generation}) and (\ref{eq:appA-subharmonic-variance}),   the Fourier and subharmonic
coefficients scale with the square root of
the turbulence strength $\suppMathCn$. Consequently, for the
same underlying Gaussian realization,
the resulting phase screen satisfies
\begin{equation}
\boldsymbol\phi(\suppMathCn)
=
\sqrt{\gamma}\,
\boldsymbol\phi(\suppMathCnref), \quad \gamma=\frac{\suppMathCn}{\suppMathCnref}.
\label{eq:appA-phase-scaling}
\end{equation}

With the wavelength, propagation-layer thickness,
inner and outer scales held fixed, this scaling relation offers
two advantages. First, phase screens at different
turbulence strengths can be obtained by simply
rescaling reference realizations, without repeating
Fourier synthesis or subharmonic compensation.
Second, it preserves the normalized spatial
correlation structure, allowing a common PCA basis
to be used across different turbulence strengths.

Accordingly, the covariance satisfies
\begin{equation}
{
\mathbf C_\phi(\suppMathCn)
=
\gamma\,\mathbf C_{\phi,\mathrm{ref}}
}
\label{eq:appA-covariance-scaling}
\end{equation}
where $\mathbf C_{\phi,\mathrm{ref}}$
denotes the covariance at the reference
turbulence strength $\suppMathCnref$. Since
$\mathbf C_{\phi,\mathrm{ref}}\in\suppMathR^{d\times d}$
is symmetric and positive semidefinite,
its eigendecomposition is
\begin{equation}
\mathbf C_{\phi,\mathrm{ref}}
=
\mathbf V_{\mathrm{ref}}
\boldsymbol\Lambda_{\mathrm{ref}}
\mathbf V_{\mathrm{ref}}^{\mathsf T}
=
\sum_{j=1}^{d}\lambda_{j,\mathrm{ref}}
\mathbf v_{j,\mathrm{ref}}
\mathbf v_{j,\mathrm{ref}}^{\mathsf T},
\qquad
\lambda_{1,\mathrm{ref}}\ge\cdots\ge
\lambda_{d,\mathrm{ref}}\ge0,
\label{eq:appA-eigendecomposition}
\end{equation}
where each $\mathbf v_{j,\mathrm{ref}}\in\suppMathR^d$
represents a spatial PCA mode, and
$\mathbf V_{\mathrm{ref}}
=[\mathbf v_{1,\mathrm{ref}},\ldots,
\mathbf v_{d,\mathrm{ref}}]
\in\suppMathR^{d\times d}$
forms an orthonormal PCA basis. Then, the phase screen can be
constructed by
\begin{equation}
\begin{aligned}
\boldsymbol\phi(\suppMathCn)
&=\sqrt{\gamma}
\sum_{j=1}^{d}
\sqrt{\lambda_{j,\mathrm{ref}}}\,
\xi_j\mathbf v_{j,\mathrm{ref}}
=\sqrt{\gamma}\,
\mathbf V_{\mathrm{ref}}
\boldsymbol\Lambda_{\mathrm{ref}}^{1/2}
\boldsymbol\xi,
\end{aligned}
\label{eq:appA-KL-full}
\end{equation}
where $\xi_j$ are independent standard Gaussian
random variables, and
$\boldsymbol\xi=(\xi_1,\ldots,\xi_d)^{\mathsf T}
\sim\mathcal N(\mathbf0_d,\mathbf I_d)$.

Retaining only the leading $r$ PCA modes
gives the truncated PCA representation
\begin{equation}
\boldsymbol\phi_r(\suppMathCn)
=
\sqrt{\gamma}\,
\mathbf V_{r,\mathrm{ref}}
\boldsymbol\Lambda_{r,\mathrm{ref}}^{1/2}
\boldsymbol\xi_r,
\qquad
\boldsymbol\xi_r\sim
\mathcal N(\mathbf0_r,\mathbf I_r).
\label{eq:appA-KL-r}
\end{equation}
where
$\mathbf V_{r,\mathrm{ref}}
=[\mathbf v_{1,\mathrm{ref}},\ldots,
\mathbf v_{r,\mathrm{ref}}]
\in\suppMathR^{d\times r}$,
$\boldsymbol\Lambda_{r,\mathrm{ref}}
=\operatorname{diag}(\lambda_{1,\mathrm{ref}},
\ldots,\lambda_{r,\mathrm{ref}})
\in\suppMathR^{r\times r}$, and
$\boldsymbol\xi_r=(\xi_1,\ldots,\xi_r)^{\mathsf T}
\in\suppMathR^r$.
Consequently, a phase screen with $d$ spatial
samples can be approximated using only $r$
Gaussian coordinates.

For a large spatial grid, directly constructing
and diagonalizing the $d\times d$ covariance
matrix is computationally expensive.
Given $M$ independently generated reference
phase screens at $\suppMathCnref$, we construct the
following matrix
\begin{equation}
\boldsymbol\Phi_{\mathrm{ref}}
=
\left[
\boldsymbol\phi^{(1)}-\bar{\boldsymbol\phi},
\ldots,
\boldsymbol\phi^{(M)}-\bar{\boldsymbol\phi}
\right]
 \approx \left[
\boldsymbol\phi^{(1)},
\ldots,
\boldsymbol\phi^{(M)}
\right] \in\suppMathR^{d\times M}
\label{eq:appA-sample-matrix}
\end{equation}
where $\boldsymbol\phi^{(m)}\in\mathbb R^d$ denotes
the $m$-th reference phase screen and the sample
mean $\bar{\boldsymbol\phi}$ is approximately zero
owing to the zero-mean Gaussian synthesis of the
phase screens. The empirical spatial covariance matrix is
given by
\begin{equation}
\widehat{\mathbf C}_{\phi,\mathrm{ref}}
=
\frac{
\boldsymbol\Phi_{\mathrm{ref}}
\boldsymbol\Phi_{\mathrm{ref}}^{\mathsf T}
}{M-1}
\in\suppMathR^{d\times d}.
\label{eq:appA-empirical-covariance}
\end{equation}

Since the spatial dimension $d$ is typically
much larger than the number of reference
screens $M$, to reduce the computational cost
of eigenvalue decomposition, we instead consider
the smaller matrix
\begin{equation}
\mathbf G
=
\frac{
\boldsymbol\Phi_{\mathrm{ref}}^{\mathsf T}
\boldsymbol\Phi_{\mathrm{ref}}
}{M-1}
\in\suppMathR^{M\times M},
\label{eq:appA-snapshot}
\end{equation}
which has the same nonzero eigenvalues as
$\widehat{\mathbf C}_{\phi,\mathrm{ref}}$.

For an eigenpair
$\mathbf G\mathbf u_j
=\widehat\lambda_j\mathbf u_j$,
where $\mathbf u_j\in\suppMathR^M$,
$\widehat\lambda_j>0$, and
$\|\mathbf u_j\|_2=1$, the corresponding spatial PCA mode is recovered as
\begin{equation}
\widehat{\mathbf v}_j
=
\frac{
\boldsymbol\Phi_{\mathrm{ref}}\mathbf u_j
}{
\sqrt{(M-1)\widehat\lambda_j}
}
\in\suppMathR^d.
\label{eq:appA-snapshot-modes}
\end{equation}

\subsection{Numerical Validation of the PCA-Based Representation}
\label{app:pca-validation}

To validate the spatial statistical properties of the
PCA-based phase-screen representation underlying
our reduced-dimensional physical channel model,
we employ the phase structure function and its
normalized $L_2$ error.
According to \cite{supp-AndrewsPhillips2005},
the phase structure function is defined as
\begin{equation}
D_\phi(\rho)
=
\mathbb E\left[
\left(
\phi(\mathbf x+\boldsymbol\delta)
-\phi(\mathbf x)
\right)^2
\right],
\quad
\rho=\|\boldsymbol\delta\|_2,
\label{eq:appA-structure-definition}
\end{equation}
where $\mathbf x$ denotes the transverse spatial
position and $\boldsymbol\delta$ is the spatial
separation vector. For statistically homogeneous
and isotropic turbulence, the phase structure
function depends only on the separation distance
$\rho$.

Additionally, to quantify the overall discrepancy between
the reference and truncated PCA phase structure
functions, we define the normalized $L_2$ error as
\begin{equation}
\mathcal E_r
=
\sqrt{
\frac{
\displaystyle\sum_{k=1}^{N_\rho}
\left[
\widehat D_{\phi,r}(\rho_k)
-\widehat D_{\phi,\mathrm{ref}}(\rho_k)
\right]^2
}{
\displaystyle\sum_{k=1}^{N_\rho}
\widehat D_{\phi,\mathrm{ref}}^2(\rho_k)
}
}
,
\label{eq:appA-structure-nrmse}
\end{equation}
where $\widehat D_{\phi,r}$ and
$\widehat D_{\phi,\mathrm{ref}}$ denote the
empirical phase structure functions of the
truncated PCA and reference phase screens,
respectively, and $N_\rho$ is the number of distinct
spatial separation distances.
For the discretized phase screens, the spatial separation distances are given by $\rho_k=\Delta x\sqrt{\ell_x^2+\ell_y^2}$, where $\Delta x$ denotes the spatial sampling interval, and $\ell_x$ and $\ell_y$ are integer pixel displacements along the two transverse directions.

In the numerical simulations, we generate $M=8192$ reference phase screens using Eq.~\eqref{eq:appA-total-phase-screen} at $C_{n,\mathrm{ref}}^2=10^{-13}\,\mathrm{m}^{-2/3}$, with $\lambda=1550\,\mathrm{nm}$ and $\Delta z=20\,\mathrm{m}$, on a $384\times384$ spatial grid with $\Delta x=2.5\,\mathrm{mm}$. The resulting matrix $\boldsymbol\Phi_{\mathrm{ref}}$ is used to extract and store the PCA basis $\mathbf V_{r,\mathrm{ref}}$ and eigenvalues $\boldsymbol\Lambda_{r,\mathrm{ref}}$. For each truncation rank $r\in\{16,32,48,64,96,128\}$, 8192 independently sampled PCA phase screens are generated using Eq.~\eqref{eq:appA-KL-r} and compared with a separate ensemble of 8192 reference phase screens.

\begin{figure}[htbp]
\centering
\begin{minipage}[t]{0.49\linewidth}
    \centering
    \includegraphics[width=\linewidth]
    {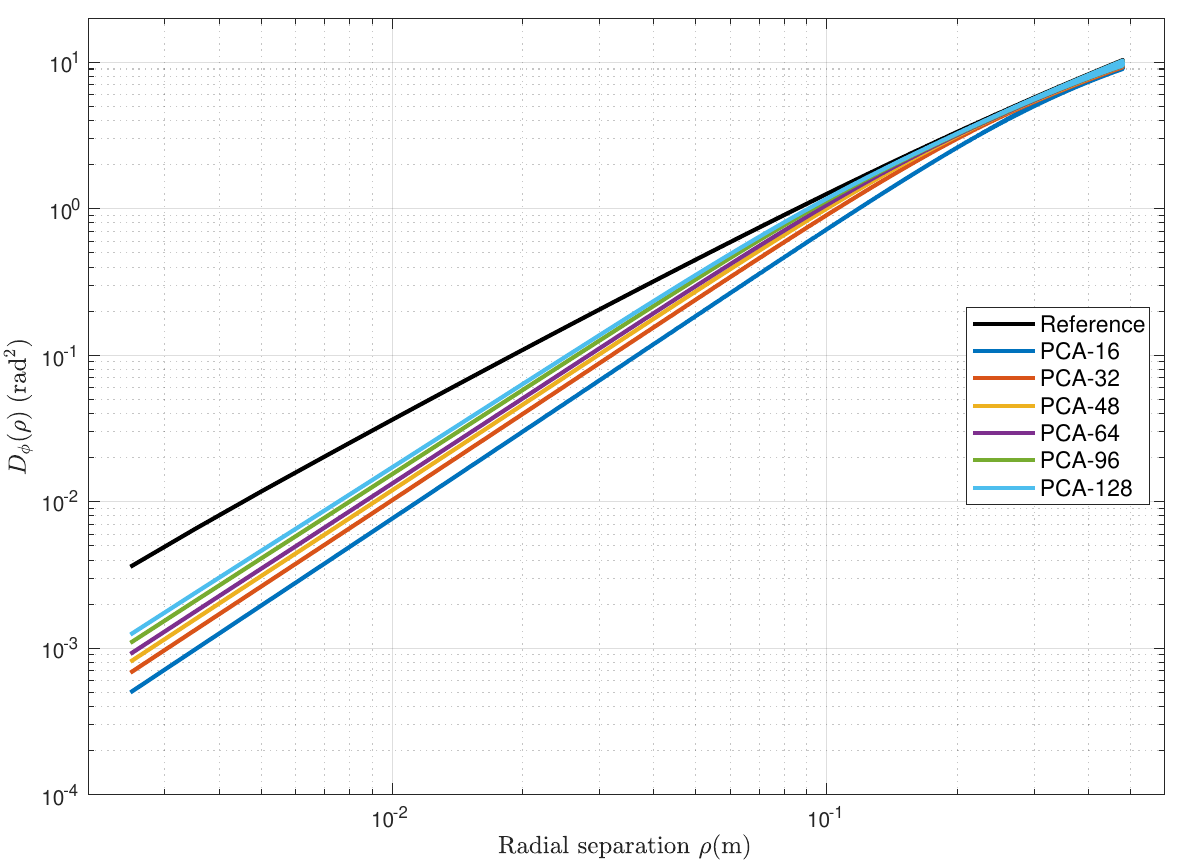}

    \smallskip
    \textbf{(a)}
\end{minipage}
\hfill
\begin{minipage}[t]{0.49\linewidth}
    \centering
    \includegraphics[width=\linewidth]
    {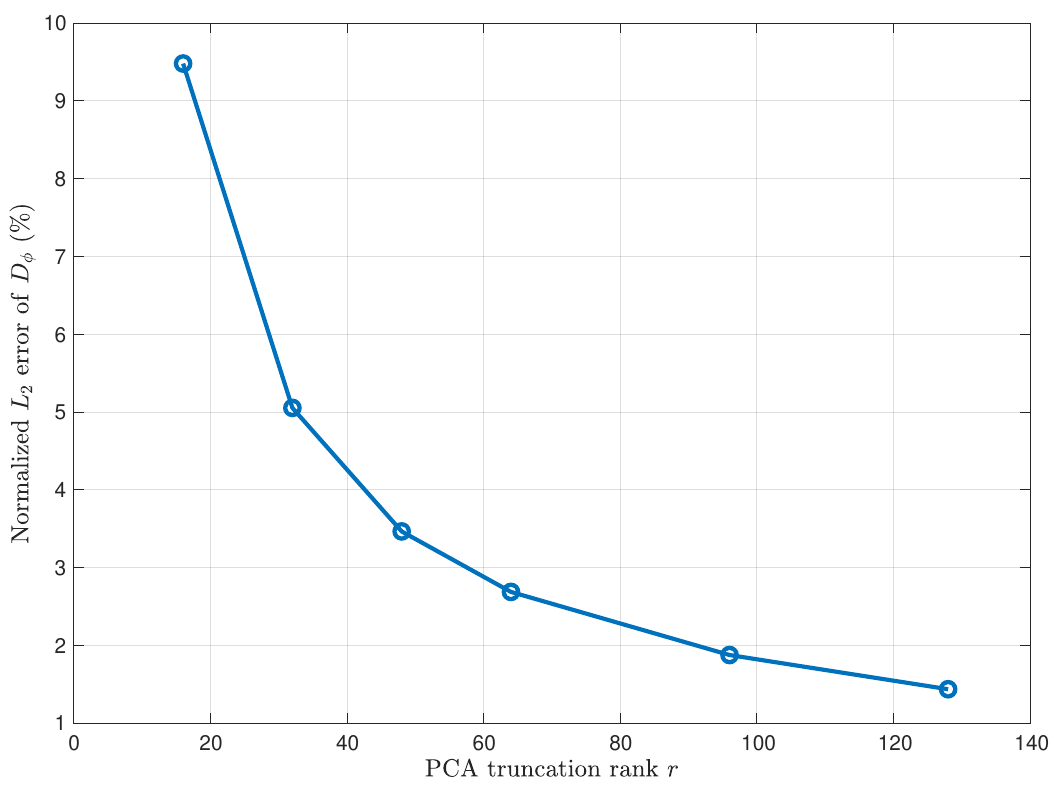}

    \smallskip
    \textbf{(b)}
\end{minipage}

\caption{
Statistical validation of the truncated PCA
representation.
(a) Phase structure functions of the reference
and truncated PCA phase screens.
(b) Normalized $L_2$ error versus PCA
truncation rank $r$.
Results are obtained using 8192 independent
phase-screen realizations per configuration.
}

\label{fig:appA-pca-validation}
\end{figure}

Figure~\ref{fig:appA-pca-validation}(a) compares
the phase structure functions of the reference
and truncated PCA phase screens.
As the PCA truncation rank increases,
the corresponding structure functions
progressively approach the reference curve.
Larger relative deviations occur at small
spatial separations, whereas improved agreement
is observed at larger separations.

Figure~\ref{fig:appA-pca-validation}(b) further
quantifies the statistical approximation
accuracy using the normalized $L_2$ error.
The error decreases monotonically with
increasing PCA truncation rank, from
approximately $9.5\%$ at $r=16$ to
$1.4\%$ at $r=128$.
In particular, retaining $r=64$ PCA modes
yields an overall phase-structure error
of approximately $2.7\%$.

Next, we examine the numerical consistency
with the scaling law across different
turbulence strengths. Specifically,
the stored PCA basis $\mathbf V_{r,\mathrm{ref}}$
and eigenvalues $\boldsymbol\Lambda_{r,\mathrm{ref}}$
are used in Eq.~\eqref{eq:appA-KL-r}, with
the scaling factor
$\gamma=C_n^2/C_{n,\mathrm{ref}}^2$. Here, we consider
five turbulence strengths,
$C_n^2\in\{10^{-15},3\times10^{-15},
10^{-14},3\times10^{-14},7\times10^{-14}\}
\,\mathrm{m}^{-2/3}$,
while keeping all other physical parameters unchanged.
For each turbulence strength, 8192 independent
reference phase screens are generated using
Eq.~\eqref{eq:appA-total-phase-screen}.
Meanwhile, 8192 independent PCA phase screens
are generated for each truncation rank
$r\in\{16,32,48,64,96,128\}$
using the fixed reference PCA parameters
and Eq.~\eqref{eq:appA-KL-r}.

\begin{figure}[htbp]
\centering
\includegraphics[width=0.45\linewidth]
{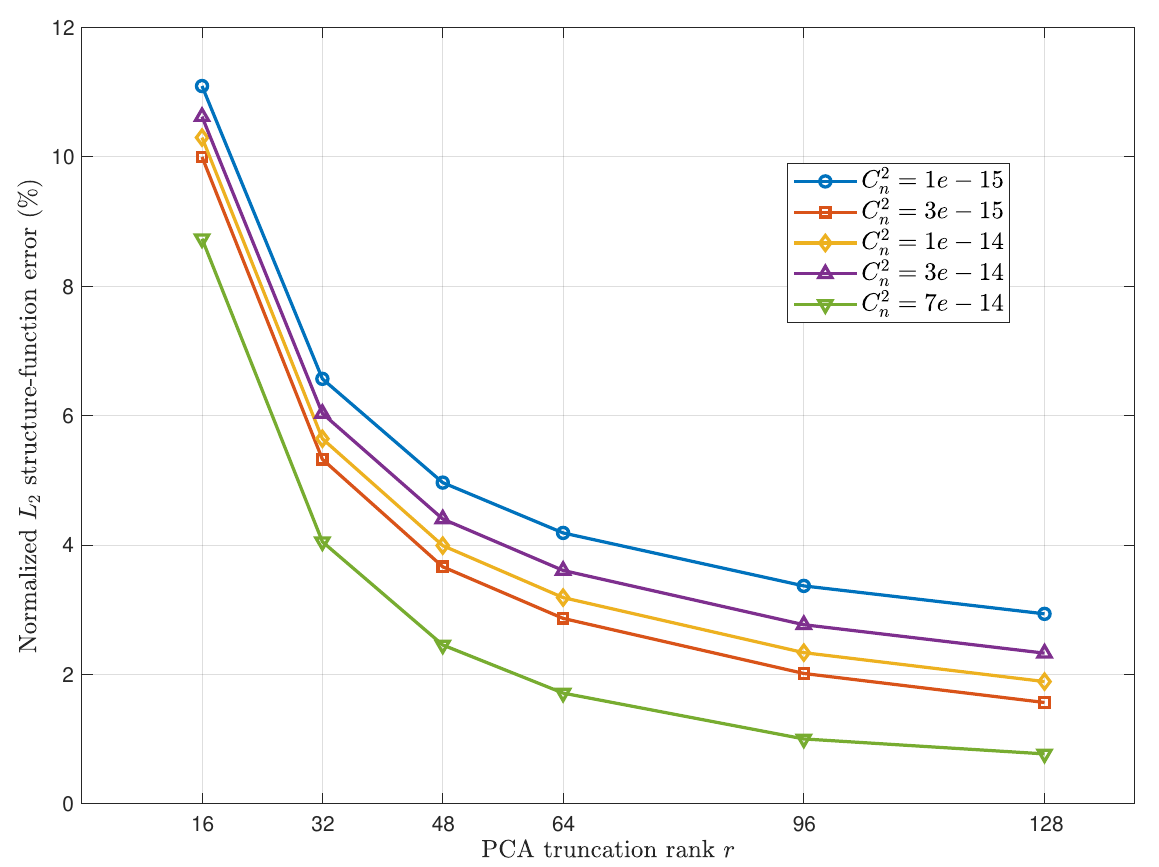}
\caption{
Normalized $L_2$ structure-function error
versus PCA truncation rank $r$ for five
turbulence strengths, using the fixed
reference PCA parameters and 8192
independent realizations per configuration.
}
\label{fig:appA-pca-scaling}
\end{figure}

Similar to the trend observed in Fig.~\ref{fig:appA-pca-validation}(b), Fig.~\ref{fig:appA-pca-scaling} shows that the normalized $L_2$ error decreases consistently with increasing PCA truncation rank $r$ across all five turbulence strengths. The errors decrease from approximately $8.7$--$11.1\%$ at $r=16$ to $0.7$--$3.0\%$ at $r=128$. These numerical results are consistent with
the derived turbulence scaling law and
demonstrate that the shared PCA representation
preserves the dominant spatial statistics of
atmospheric turbulence phase screens across
different turbulence strengths.
This provides a statistical foundation for the
reduced-dimensional physical parameterization
of atmospheric turbulence channels.

\clearpage
\suppnote{Physics-Guided Atmospheric Turbulence Channel Estimation with Optical Probes and Phase Diversity}{supp:S2}

\subsection{Physical Channel Parameterization and Intensity-Only Identifiability}
\label{app:optical-channel}

In the widely used split-step Fourier method \cite{supp-Schmidt2010,supp-Fleck1976},
optical propagation through distributed atmospheric
turbulence is represented by alternating phase
modulation and free-space diffraction.
For a propagation model consisting of $S$ phase
screens, the phase modulation at the $s$-th screen
is described by
$\mathbf T_s=\operatorname{diag}
(e^{\mathrm i\boldsymbol\phi_s})$,
where $\boldsymbol\phi_s$ denotes the corresponding
phase distribution.
The operator $\mathbf D_s$ describes the
free-space diffraction preceding the $s$-th
phase screen; any additional propagation to the
receiver plane is included in the measurement model.
As in the main text, $\mathbf D_s=\mathbf F^\dagger
\mathbf P_{\Delta z_s}\mathbf F$, where
$[\mathbf P_{\Delta z_s}]_{mm}=
\exp[-\mathrm i\pi\lambda\Delta z_s(f_{x,m}^2+f_{y,m}^2)]$
at transverse spatial frequencies $(f_{x,m},f_{y,m})$.
The common propagation phase is omitted.
Note that these two operators generally do not commute \cite{supp-Peters2025}. Nevertheless, the split-step
approximation remains valid when the
propagation step size is sufficiently
small to control the splitting error
arising from their noncommutativity. Based on the description
in Supplementary Note~\ref{suppS1}, each phase screen can be
approximated as
\begin{equation}
\boldsymbol\phi_s
\approx
\sqrt{\gamma_s}\,
\mathbf V_{r,\mathrm{ref}}
\boldsymbol\Lambda_{r,\mathrm{ref}}^{1/2}
\boldsymbol\xi_s,
\qquad
\boldsymbol\xi_s\in\suppMathR^r,
\label{eq:appA-screen-s}
\end{equation}
where $\gamma_s=C_{n,s}^2/C_{n,\mathrm{ref}}^2$
denotes the turbulence-strength scaling factor
for the $s$-th layer, assuming equal layer thicknesses. Accordingly, the PCA-parameterized
propagation channel is given by
\begin{equation}
\mathbf H_{\mathrm{PCA}}(\boldsymbol\xi)
=
\bigl(\mathbf T_S(\boldsymbol\xi_S)\mathbf D_S\bigr)
\cdots
\bigl(\mathbf T_1(\boldsymbol\xi_1)\mathbf D_1\bigr),
\qquad
\boldsymbol\xi
=
[\boldsymbol\xi_1^{\mathsf T},\ldots,
\boldsymbol\xi_S^{\mathsf T}]^{\mathsf T}
\in\suppMathR^{d_\xi}, \quad d_\xi = Sr.
\label{eq:appA-channel-parameterization}
\end{equation}

Equation~\eqref{eq:appA-channel-parameterization}
establishes a reduced-dimensional physical
parameterization of the atmospheric turbulence
channel, in which the full-dimensional
propagation operator $\mathbf H_{\mathrm{PCA}}(\boldsymbol\xi)$
is implicitly represented by the PCA
coefficient vector
$\boldsymbol\xi\in\suppMathR^{d_\xi}$. In conventional communication systems,
channel estimation is commonly performed
using known pilot signals
\cite{supp-Zhou2026Pilots}.
A similar approach can be adopted for
atmospheric turbulence channel estimation,
where known complex optical fields serve
as probing signals. Before exploiting the physical structure of the turbulence channel, we first examine the intensity-only identifiability of a general complex channel in a finite-dimensional modal space.

\begin{figure}[htbp]
\centering
\includegraphics[width=0.7\linewidth]
{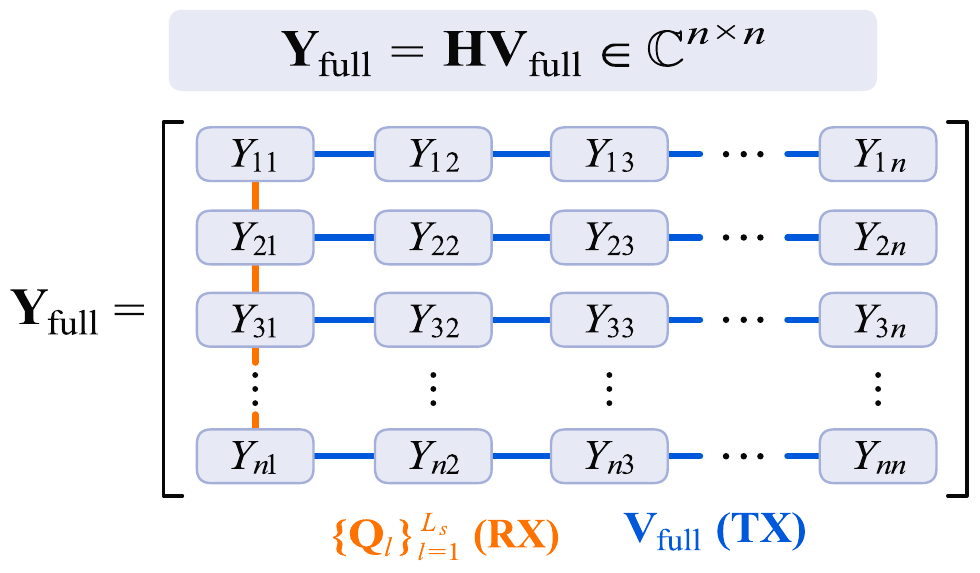}
\caption{
Structural complementarity of TX probing and RX
phase diversity in the received complex optical field
matrix $\mathbf Y_{\mathrm{full}}=\mathbf H\mathbf V_{\mathrm{full}}$.
}
\label{fig:tx-rx-complementarity}
\end{figure}

\begin{theorem}[Complementary intensity-only channel identification]
\label{thm:general-intensity-identification}
For an arbitrary complex optical channel
$\mathbf H\in\mathbb C^{n\times n}$, where $n=N_x^2$,
let $\mathbf V_{\mathrm{full}}=[\mathbf v_1,\ldots,\mathbf v_n]
\in\mathbb C^{n\times n}$ denote a full-rank input probe matrix,
and write $\mathbf Y_{\mathrm{full}}=\mathbf H\mathbf V_{\mathrm{full}}$.
Assume that the first column of $\mathbf Y_{\mathrm{full}}$
contains no zero entries. Under noiseless measurements,
a suitable set of TX coherent intensity measurements
determines the channel up to a diagonal unitary phase ambiguity,
\begin{equation}
\widehat{\mathbf H}_{\mathrm{TX}}
=
\mathbf D_{\boldsymbol\alpha}\mathbf H,
\qquad
\mathbf D_{\boldsymbol\alpha}
=
\operatorname{diag}
(e^{\mathrm i\alpha_1},\ldots,e^{\mathrm i\alpha_n}).
\label{eq:tx-channel-identification}
\end{equation}
Complementary receiver-side phase-modulated Fourier
intensity measurements, with suitable phase modulations,
can further resolve the relative row-phase ambiguities
$\alpha_r-\alpha_1$, $r=2,\ldots,n$, using the reference
output column. The structural
relationship between TX and RX measurements is
illustrated in Fig.~\ref{fig:tx-rx-complementarity}.
Consequently,
the joint TX/RX measurements uniquely identify
$\mathbf H$ up to a global phase, i.e.,
\begin{equation}
\widehat{\mathbf H}_{\mathrm{TX/RX}}
=
e^{\mathrm i\vartheta}\mathbf H,
\qquad \vartheta\in[0,2\pi).
\label{eq:general-channel-identification}
\end{equation}
\end{theorem}

\noindent\textit{Proof:}
See Section~\ref{app:general-channel-proof}.

\noindent\textit{Remark (Reduced probing for structured channels).}
Theorem~\ref{thm:general-intensity-identification}
establishes a sufficient condition for identifying
an arbitrary complex channel using a full-rank
probe matrix $\mathbf V_{\mathrm{full}}$.
By exploiting the spatial correlations of
turbulence phase screens, the atmospheric channel
admits a low-dimensional physical parameterization,
allowing practical probing with $K\ll n$ base probes.
We estimate the optical propagation operator through
its physical coefficients and assess its predictive
accuracy on unseen inputs. The theorem does not guarantee
uniqueness for $K\ll n$ or for the specific astigmatic masks
used in the following section.

\subsection{TX/RX Design and Measurement Model}
\label{sec:tx-rx-design}

Guided by the structural complementarity established
in Theorem~\ref{thm:general-intensity-identification},
we present the design of TX probing fields and
RX phase diversity masks, followed by the
corresponding joint intensity measurement model.

\paragraph{TX probing design.}

Following the input probing principle established
in Theorem~\ref{thm:general-intensity-identification},
we design $K$ linearly independent TX probing fields
such that the probing matrix
\begin{equation}
\mathbf P
=
[\mathbf p_1,\ldots,\mathbf p_K]
\in\mathbb C^{n\times K},
\qquad K\ll n,
\label{eq:tx-probing-matrix}
\end{equation}
satisfies
\begin{equation}
\operatorname{rank}(\mathbf P)
=
\operatorname{rank}(\mathbf P^\dagger\mathbf P)
=K.
\label{eq:tx-full-rank}
\end{equation}

Among commonly used structured optical beams,
Hermite--Gaussian (HG) and Laguerre--Gaussian (LG)
modes naturally satisfy this requirement owing to
their spatial orthogonality in the ideal setting.
In this work, we employ HG modes owing to their
separable Cartesian structure and convenient
optical implementation.

Although orthogonality ensures independent probing
directions, individual HG modes may exhibit weak
local responses under particular turbulence
realizations, limiting coherent interference for
phase recovery. Inspired by Haar-random pilot
designs in wireless communications~\cite{supp-marti2023mitigating},
we introduce Haar-random unitary mixing within
the selected HG modal subspace to reduce dependence
on individual HG modes while preserving probe
orthogonality. Let $\mathbf B_{\mathrm{HG}}\in\mathbb C^{n\times K}$
contain $K$ orthonormal HG modes, satisfying
$\mathbf B_{\mathrm{HG}}^\dagger
\mathbf B_{\mathrm{HG}}=\mathbf I_K$.
The TX probing matrix is constructed as
\begin{equation}
\begin{aligned}
\mathbf P
&=\mathbf B_{\mathrm{HG}}\mathbf C
=[\mathbf p_1,\ldots,\mathbf p_K],
\mathbf p_k
=\mathbf B_{\mathrm{HG}}\mathbf c_k,
\qquad k=1,\ldots,K,\\
\mathbf C^\dagger\mathbf C
&=\mathbf I_K,
\end{aligned}
\label{eq:tx-randomized-probing}
\end{equation}
where $\mathbf C=[\mathbf c_1,\ldots,\mathbf c_K]
\in\mathbb C^{K\times K}$ is a Haar-distributed
unitary matrix independent of $\mathbf H$. This construction randomizes the probing basis
within the selected HG modal subspace while
preserving the orthogonality of the probes,
i.e., $\mathbf P^\dagger\mathbf P=\mathbf I_K$. In practice, $\mathbf C$ is generated as the polar
factor of a complex Gaussian random matrix
$\mathbf G\in\mathbb C^{K\times K}$ with independent
$\mathcal{CN}(0,1)$ entries. Given its singular value
decomposition (SVD)
$\mathbf G=\mathbf U_G\boldsymbol\Sigma_G
\mathbf V_G^\dagger$, we set
\begin{equation}
\mathbf C=\mathbf U_G\mathbf V_G^\dagger.
\label{eq:haar-polar-factor}
\end{equation}
The resulting matrix $\mathbf C$ is Haar distributed
on the unitary group $\mathrm U(K)$~\cite{supp-TulinoVerdu2004}
and is kept fixed throughout the measurement acquisition.

The corresponding output-field matrix for the actual reduced TX probes is
\begin{equation}
\mathbf Y_{\mathrm P}=\mathbf H\mathbf P
=[\mathbf H\mathbf p_1,\ldots,\mathbf H\mathbf p_K]
\in\mathbb C^{n\times K}.
\label{eq:tx-output-field-matrix}
\end{equation}

Following the coherent superposition principle
established in Lemma~\ref{lem:input-phase-recovery},
we construct the TX preparation set from the
Haar-randomized base probes as
\begin{equation}
\begin{aligned}
\mathcal P_{\mathrm{TX}}
={}&
\{\mathbf p_k\}_{k=1}^{K}\cup
\left\{
\frac{\mathbf p_1+\mathbf p_k}{\sqrt{2}},
\frac{\mathbf p_1+\mathrm i\mathbf p_k}{\sqrt{2}}
\right\}_{k=2}^{K}.
\end{aligned}
\label{eq:tx-preparations}
\end{equation}
The normalization factor $\sqrt{2}$ ensures equal
input optical power under the orthonormality
condition $\mathbf P^\dagger\mathbf P=\mathbf I_K$.

\paragraph{RX phase diversity design.}

Although Lemma~\ref{lem:receiver-phase-recovery}
establishes theoretical recoverability through
phase modulation at a single spatial sampling
position, the reference correlations in
Eq.~\eqref{eq:lem2-rx-correlation} depend on the
local field amplitude at the selected position.
Structured optical fields may exhibit intrinsic
intensity nulls, while atmospheric turbulence may
induce substantial local intensity fluctuations.
To mitigate this sensitivity, we employ full-field
phase modulation to introduce relative phase
diversity across spatial sampling positions,
as motivated by Eq.~\eqref{eq:lem2-rx-intensity}.

Inspired by astigmatic phase diversity in optical
wavefront sensing~\cite{supp-Johnson2024}, we adopt
the conventional quadratic astigmatic phase
transformation~\cite{supp-shiloh2015unveiling}
with uniformly spaced coefficient angles:
\begin{equation}
\begin{aligned}
\psi_l(\bar x,\bar y)
&=
a\left[
(\bar x^2-\bar y^2)\cos\beta_l
+2\bar x\bar y\sin\beta_l
\right],\\
\beta_l
&=
\frac{2\pi(l-1)}{L},
\qquad l=1,\ldots,L,
\end{aligned}
\label{eq:rx-astigmatic-mask}
\end{equation}
where $a$ controls the phase modulation strength
and $\beta_l$ determines the astigmatic coefficient
direction. The transverse coordinates are normalized
to $[-1,1]$ according to
\begin{equation}
\bar x=\frac{2(j-1)}{N_x-1}-1,
\qquad
\bar y=\frac{2(i-1)}{N_x-1}-1,
\end{equation}
where $i,j=1,\ldots,N_x$ denote the row and column
indices of the spatial sampling grid, respectively.
The uniformly spaced coefficient angles are chosen
to provide complementary spatial phase modulation
across the RX masks.

\begin{figure}[h]
    \centering
    \includegraphics[width=\textwidth]{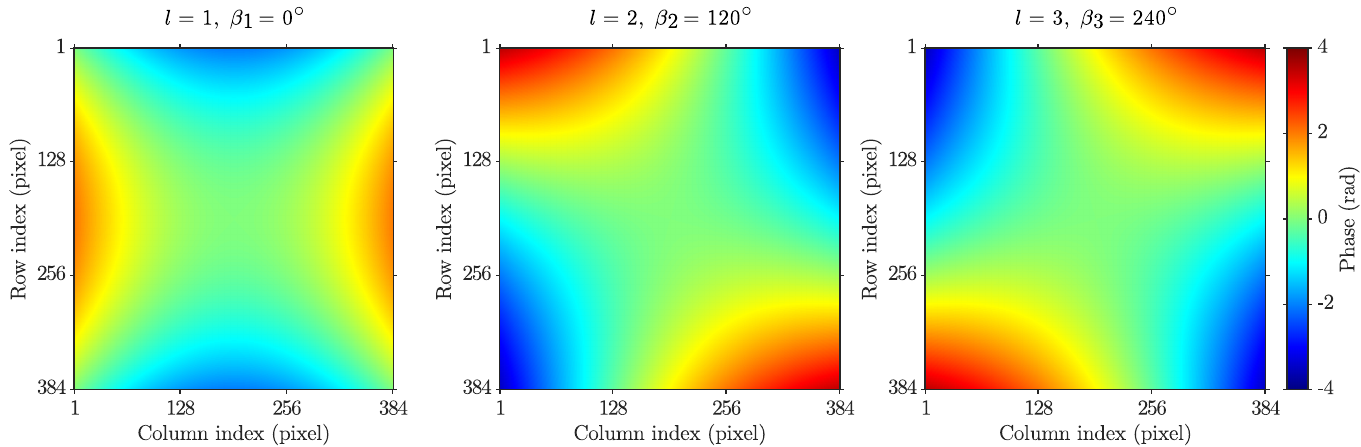}
    \caption{Illustrative spatial phase distributions of
    three RX astigmatic phase masks for the example
    $L=3$, shown on a $384\times384$ grid with $a=2$. }
    \label{fig:rx-phase-masks}
\end{figure}

The corresponding RX optical diversity operators
are given by
\begin{equation}
\mathbf Q_l
=
\mathbf F\boldsymbol\Phi_l,
\qquad
\boldsymbol\Phi_l
=
\operatorname{diag}
\bigl(e^{\mathrm i\boldsymbol\psi_l}\bigr),
\quad l=1,\ldots,L,
\label{supp-eq:rx-diversity-operator}
\end{equation}
where $\mathbf F$ is the unitary two-dimensional
discrete Fourier transform defined in
Eq.~\eqref{eq:spatial-fourier-transform}, and
$\boldsymbol\psi_l$ denotes the vectorized
phase profile of the $l$-th RX mask.
Figure~\ref{fig:rx-phase-masks} illustrates
the phase profiles for $L=3$.

\paragraph{Joint TX/RX intensity measurement model.}

Based on the above TX/RX designs, the TX intensity
measurements are given by
\begin{equation}
\mathbf i_{\mathrm{TX}}(\mathbf q)
=
|\mathbf H\mathbf q|^{\odot 2},
\qquad
\mathbf q\in\mathcal P_{\mathrm{TX}},
\label{eq:tx-intensity-measurement}
\end{equation}
which provide the intra-row relative-phase
constraints.

For RX phase diversity, the optical diversity
operators $\{\mathbf Q_l\}_{l=1}^{L}$ are applied
to a selected subset of the base TX probes,
\begin{equation}
\mathcal P_{\mathrm{RX}}
=
\{\mathbf p_{j_\nu}\}_{\nu=1}^{R}
\subseteq
\{\mathbf p_k\}_{k=1}^{K},
\qquad R\leq K,
\label{supp-eq:rx-probe-subset}
\end{equation}
where $R$ denotes the number of selected probes
and $j_1,\ldots,j_R$ are distinct indices in
$\{1,\ldots,K\}$.

The corresponding RX intensity measurements are
given by
\begin{equation}
\mathbf i_{\mathrm{RX}}(\mathbf p_{j_\nu},\mathbf Q_l)
=
|\mathbf Q_l\mathbf H\mathbf p_{j_\nu}|^{\odot 2},
\qquad
\nu=1,\ldots,R,\quad l=1,\ldots,L,
\label{eq:rx-design-intensity}
\end{equation}
which provide complementary constraints on
the inter-row relative phases.

The TX and RX branches acquire $3K-2$ and $RL$
intensity images, respectively. Thus, the total
number of intensity images is
\begin{equation}
M_{\mathrm{TX}}=3K-2,\qquad
M_{\mathrm{RX}}=RL,
\qquad
M_{\mathrm{meas}}
=3K-2+RL.
\label{supp-eq:total-measurements}
\end{equation}

\subsection{Probabilistic Multi-Start Channel Estimation}
\label{sec:posterior-learning}

Following the turbulence scaling law in
Eq.~\eqref{eq:appA-KL-r}, the reference PCA
synthesis matrix
$\mathbf V_{r,\mathrm{ref}}
\boldsymbol\Lambda_{r,\mathrm{ref}}^{1/2}$
is retained across different
turbulence strengths, as validated by the phase
structure function comparisons in
Fig.~\ref{fig:appA-pca-scaling}.
Consequently, the unknown turbulence realization
is characterized by the reduced-dimensional
random coefficients
\begin{equation}
\boldsymbol\xi
=
[\boldsymbol\xi_1^{\mathsf T},\ldots,
\boldsymbol\xi_S^{\mathsf T}]^{\mathsf T}
\in\mathbb R^{d_\xi},\qquad d_\xi=Sr.
\end{equation}

Despite this reduced-dimensional representation,
the nonlinear mapping from the physical
coefficients to intensity measurements may
admit multiple exact or approximately
measurement-consistent solutions.
Moreover, the discrepancy between the full
channel generated with the fast Fourier transform and
three subharmonic levels (FFT+3SH) in
Eq.~\eqref{eq:appA-total-phase-screen} and its truncated PCA
representation further complicates the
inverse problem.
These considerations motivate probabilistic multi-start channel estimation.

\paragraph{Multiple candidate generation.}
According to Eq.~\eqref{eq:appA-KL-r}, the normalized
PCA coefficients follow a standard Gaussian
distribution. Under the independent phase-screen
model, we have
\begin{equation}
\boldsymbol\xi
\sim
\mathcal N(\mathbf 0,\mathbf I_{d_\xi}).
\label{eq:normalized-pca-statistics}
\end{equation}

The known turbulence strength is accounted for by the
layer-dependent scaling factors in
Eq.~\eqref{eq:appA-screen-s}.
To account for potentially multiple solutions
of the nonlinear inverse problem, we generate
$M_{\mathrm c}$ independent candidate
initializations:
\begin{equation}
\boldsymbol\xi^{(m)}
\overset{\mathrm{i.i.d.}}{\sim}
\mathcal N(\mathbf 0,\mathbf I_{d_\xi}),
\label{eq:random-candidate-initialization}
\end{equation}
for $m=1,\ldots,M_{\mathrm c}$.

These candidates represent different plausible
turbulence realizations within the same physical
parameter space, allowing the estimation
to explore multiple regions of the nonlinear
solution space.

\paragraph{Measurement-consistency screening
and multi-start physical refinement.}
Let $\mathbf i_{\mathrm{TX}}$ and $\mathbf i_{\mathrm{RX}}$
denote the stacked measured intensity vectors of the two branches.
For a given $\boldsymbol\xi$, let $\widehat{\mathbf i}_{\mathrm{TX}}$
and $\widehat{\mathbf i}_{\mathrm{RX}}$ denote the corresponding
predictions obtained from $\mathbf H_{\mathrm{PCA}}(\boldsymbol\xi)$.
To balance the contributions of the two measurement
branches, we define the normalized residual
\begin{equation}
\mathbf r(\boldsymbol\xi)
=
\begin{bmatrix}
\displaystyle
\sqrt{w_{\mathrm{TX}}}
\frac{
\widehat{\mathbf i}_{\mathrm{TX}}
-\mathbf i_{\mathrm{TX}}
}{
\|\mathbf i_{\mathrm{TX}}\|_2
}
\\[10pt]
\displaystyle
\sqrt{w_{\mathrm{RX}}}
\frac{
\widehat{\mathbf i}_{\mathrm{RX}}
-\mathbf i_{\mathrm{RX}}
}{
\|\mathbf i_{\mathrm{RX}}\|_2
}
\end{bmatrix},
\label{eq:posterior-residual}
\end{equation}
where $w_{\mathrm{TX}}$ and $w_{\mathrm{RX}}$
are the branch weights defined as
\begin{equation}
w_{\mathrm{TX}}
=
\frac{M_{\mathrm{TX}}}{M_{\mathrm{meas}}},
\qquad
w_{\mathrm{RX}}
=
\frac{M_{\mathrm{RX}}}{M_{\mathrm{meas}}}.
\label{eq:branch-weights}
\end{equation}

The weights are computed for each measurement configuration.
For the reference configuration $K=9$, $R=1$, and $L=3$,
$M_{\mathrm{TX}}=25$ and $M_{\mathrm{RX}}=3$, giving $M_{\mathrm{meas}}=28$.
When RX measurements are absent, the RX residual is
omitted and $w_{\mathrm{TX}}=1$.
With both branches present, the squared residual norm
$\|\mathbf r(\boldsymbol\xi)\|_2^2$ gives the objective
\begin{equation}
\mathcal J(\boldsymbol\xi)
=
w_{\mathrm{TX}}
\frac{\|\widehat{\mathbf i}_{\mathrm{TX}}-\mathbf i_{\mathrm{TX}}\|_2^2}
{\|\mathbf i_{\mathrm{TX}}\|_2^2}
+
w_{\mathrm{RX}}
\frac{\|\widehat{\mathbf i}_{\mathrm{RX}}-\mathbf i_{\mathrm{RX}}\|_2^2}
{\|\mathbf i_{\mathrm{RX}}\|_2^2}.
\label{eq:posterior-intensity-objective}
\end{equation}

\begin{figure}[htbp]
    \centering
    \includegraphics[width=0.75\linewidth]
    {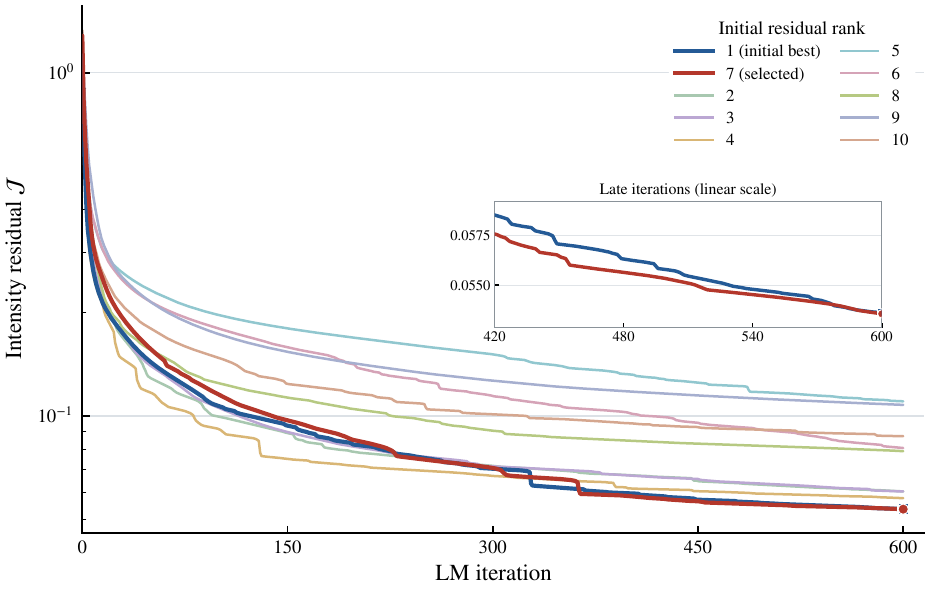}
    \caption{
    Representative LM refinement trajectories at
    $C_n^2=7\times10^{-14}\,\mathrm{m}^{-2/3}$
    for a 2-km propagation link with
    $S=100$ phase screens and $r=64$ PCA modes
    per screen.
    The measurement configuration is
    $K=9$, $R=1$, and $L=3$, yielding
    $M_{\mathrm{meas}}=28$ intensity images.
    The estimation parameters are
    $M_{\mathrm c}=100$, $M_{\mathrm r}=10$,
    and $T_{\mathrm{LM}}=600$.
    The inset shows the late-stage refinement
    trajectories of the candidates initially
    ranked first and seventh.
    }
    \label{fig:multistart-gnlm}
\end{figure}

Owing to the nonlinearity of the intensity-only
inverse problem and the discrepancy between the
true channel and its truncated PCA representation,
the estimation may be sensitive to initialization.
As illustrated in Fig.~\ref{fig:multistart-gnlm},
the candidate initially ranked seventh achieves
the lowest final objective value, outperforming
the initially best-ranked candidate.
This motivates a multi-start refinement strategy
in which the $M_{\mathrm r}$ candidates with the
smallest initial objective values are retained
and independently refined using the
Levenberg--Marquardt (LM) method.

At iteration $k$, the trial update is given by
\begin{equation}
\boldsymbol\xi_{k+1}
=
\boldsymbol\xi_k
-
\left(
\mathbf J_k^{\mathsf T}\mathbf J_k
+
\mu_k\mathbf I_{d_\xi}
\right)^{-1}
\mathbf J_k^{\mathsf T}\mathbf r_k,
\label{eq:posterior-gnlm}
\end{equation}
where $\mathbf r_k=\mathbf r(\boldsymbol\xi_k)$,
$\mathbf J_k=\partial\mathbf r_k/
\partial\boldsymbol\xi_k$,
and $\mu_k$ is the adaptive damping parameter,
initialized as $\mu_0=10^{-3}$ and adjusted
according to the reduction of $\mathcal J$
following the Levenberg--Marquardt
principle~\cite{supp-marquardt1963algorithm}.

Among the refined candidates
$\{\widetilde{\boldsymbol\xi}^{(b)}\}_{b=1}^{M_{\mathrm r}}$,
the final estimate is selected as
\begin{equation}
\widehat{\boldsymbol\xi}
=
\underset{
\boldsymbol\xi\in
\{\widetilde{\boldsymbol\xi}^{(b)}\}_{b=1}^{M_{\mathrm r}}
}{\arg\min}
\mathcal J(\boldsymbol\xi),
\qquad
\widehat{\mathbf H}
=
\mathbf H_{\mathrm{PCA}}(\widehat{\boldsymbol\xi}).
\label{eq:posterior-estimated-H}
\end{equation}

The multi-start strategy mitigates initialization
sensitivity without requiring additional intensity
measurements.
Of $M_{\mathrm c}=100$ initial candidates, the
$M_{\mathrm r}=10$ with the lowest initial objective
values are each refined for up to $T_{\mathrm{LM}}=600$
LM iterations.
The complete estimation procedure is summarized
in Algorithm~\ref{alg:probabilistic-multistart}.

\begin{algorithm}[htbp]
\caption{Probabilistic Multi-Start Channel Estimation}
\label{alg:probabilistic-multistart}

\begin{algorithmic}[1]

\REQUIRE
TX/RX intensity measurements
$\mathbf i_{\mathrm{TX}},\mathbf i_{\mathrm{RX}}$,
turbulence strength $C_n^2$,
physical channel model $\mathbf H_{\mathrm{PCA}}$,
measurement configuration and branch weights,
candidate number $M_{\mathrm c}$,
retained candidate number $M_{\mathrm r}$,
maximum refinement iterations $T_{\mathrm{LM}}$.

\ENSURE
Estimated coefficients $\widehat{\boldsymbol\xi}$
and channel $\widehat{\mathbf H}$.

\FOR{$m=1,\ldots,M_{\mathrm c}$}
    \STATE Independently sample
    $\boldsymbol\xi^{(m)}\sim
    \mathcal N(\mathbf 0,\mathbf I_{d_\xi})$.
    \STATE Evaluate the initial objective
    $\mathcal J(\boldsymbol\xi^{(m)})$
    using Eq.~\eqref{eq:posterior-intensity-objective}.
\ENDFOR

\STATE Retain the $M_{\mathrm r}$ candidates
with the smallest initial objective values.

\FOR{$b=1,\ldots,M_{\mathrm r}$}
    \STATE Initialize the refinement with the
    $b$-th retained candidate and $\mu_0=10^{-3}$.
    \FOR{$k=0,\ldots,T_{\mathrm{LM}}-1$}
        \STATE Compute the LM trial update
        using Eq.~\eqref{eq:posterior-gnlm}.
        \STATE Accept or reject the trial update
        and adjust the damping parameter according
        to the reduction of $\mathcal J$.
        \IF{the stopping criterion is satisfied}
            \STATE \textbf{break}
        \ENDIF
    \ENDFOR
    \STATE Store the refined coefficients
    $\widetilde{\boldsymbol\xi}^{(b)}$.
\ENDFOR

\STATE Obtain $\widehat{\boldsymbol\xi}$
and $\widehat{\mathbf H}$ using
Eq.~\eqref{eq:posterior-estimated-H}.

\STATE \textbf{return}
$\widehat{\boldsymbol\xi}$ and $\widehat{\mathbf H}$.

\end{algorithmic}
\end{algorithm}

\clearpage

\newpage

\subsection{Proof of Theorem~\ref{thm:general-intensity-identification}}
\label{app:general-channel-proof}

Let $n=N_x^2$ and consider an arbitrary complex optical
channel $\mathbf H\in\mathbb C^{n\times n}$. Here $r$ indexes spatial samples, independently of the PCA rank.
Each $N_x\times N_x$ input optical field is vectorized
into $\mathbf v_j\in\mathbb C^n$, and a general
collection of $K$ base input probes is represented by
\begin{equation}
\mathbf V_K=[\mathbf v_1,\ldots,\mathbf v_K]
\in\mathbb C^{n\times K}.
\end{equation}
When a full basis is required in the identifiability
argument, we denote the corresponding square probe
matrix by $\mathbf V_{\mathrm{full}}$.

For a vectorized input optical field
$\mathbf x\in\mathbb C^n$, which may be either
a base input probe or a coherent superposition
of base probes, the TX and RX intensity
measurements are respectively given by
\begin{equation}
\begin{aligned}
\mathbf i_{\mathrm{TX}}(\mathbf x)
&=|\mathbf H\mathbf x|^{\odot 2}, \qquad
\mathbf i_{\mathrm{RX}}(\mathbf x,\mathbf Q_l)
=|\mathbf Q_l\mathbf H\mathbf x|^{\odot 2},
\end{aligned}
\label{eq:complementary-physical-measurements}
\end{equation}
where
\begin{equation}
\mathbf Q_l=\mathbf F\boldsymbol\Phi_l,
\qquad
\boldsymbol\Phi_l=
\operatorname{diag}
\left(
e^{\mathrm i\psi_{l,1}},\ldots,
e^{\mathrm i\psi_{l,n}}
\right).
\label{eq:receiver-fourier-operator}
\end{equation}
Here, $\boldsymbol\Phi_l$ represents the receiver-side
spatial phase modulation, and
$\mathbf F\in\mathbb C^{n\times n}$
denotes the two-dimensional discrete Fourier
transform, with entries given by
\begin{equation}
\begin{aligned}
F_{mr}
&=
\frac{1}{\sqrt{n}}
\exp\left[
-\frac{2\pi\mathrm i}{N_x}
(u_mx_r+v_my_r)
\right], \qquad
(x_r,y_r),(u_m,v_m)
\in\{0,\ldots,N_x-1\}^2,
\end{aligned}
\label{eq:spatial-fourier-transform}
\end{equation}
where $(x_r,y_r)$ and $(u_m,v_m)$ denote the
spatial and spatial-frequency grid indices,
respectively. The normalization factor
$1/\sqrt{n}$ ensures unitarity, i.e.,
$\mathbf F^\dagger\mathbf F=\mathbf I_n$.
We note phase-modulated Fourier intensity measurements
have been widely used for optical phase
retrieval~\cite{supp-baharlou2026wavefront}
and can be readily implemented using a phase
modulator and a Fourier lens~\cite{supp-goodman2017fourier}.

\begin{proposition}
\label{prop:probe-full-rank}
Complete identification of an arbitrary complex
channel $\mathbf H$ up to a global phase requires
$\operatorname{rank}(\mathbf V_K)=n$, and hence
$K\geq n$, when all input fields belong to
the span of the base input probes.
\end{proposition}

\noindent\textit{Proof.}
If $\operatorname{rank}(\mathbf V_K)<n$, there exists a
nonzero vector $\mathbf z\in\mathbb C^n$ such that
$\mathbf z^\dagger\mathbf V_K=0$.
Consider another channel
\begin{equation}
\mathbf H'=\mathbf H+\mathbf a\mathbf z^\dagger,
\end{equation}
where $\mathbf a\in\mathbb C^n$ is chosen such that
$\mathbf H'$ is not equivalent to $\mathbf H$
up to a global phase. Since
\begin{equation}
\mathbf H'\mathbf V_K
=
\mathbf H\mathbf V_K+
\mathbf a\mathbf z^\dagger\mathbf V_K
=
\mathbf H\mathbf V_K,
\end{equation}
we have
\begin{equation}
\begin{aligned}
|\mathbf H'\mathbf V_K|^{\odot 2}
&=|\mathbf H\mathbf V_K|^{\odot 2}
\end{aligned}
\end{equation}

Thus, $\mathbf H$ and $\mathbf H'$ are
indistinguishable under all admissible
TX and RX intensity measurements.

\begin{lemma}
\label{lem:input-phase-recovery}
Assuming that $\mathbf V_{\mathrm{full}}$ is invertible
and the reference column of
$\mathbf Y_{\mathrm{full}}=\mathbf H\mathbf V_{\mathrm{full}}$
has no zero entries, a suitable set of coherent TX intensity
measurements determines $\mathbf H$
up to a diagonal unitary phase ambiguity, i.e.,
\begin{equation}
\widehat{\mathbf H}_{\mathrm{TX}}
=
\mathbf D_{\boldsymbol\alpha}\mathbf H,
\end{equation}
where
$\mathbf D_{\boldsymbol\alpha}
=\operatorname{diag}
(e^{\mathrm i\alpha_1},\ldots,
e^{\mathrm i\alpha_n})$.
\end{lemma}

\noindent\textit{Proof.}
Select $n$ linearly independent base input probes,
including the reference probe, and set $K=n$
for this selected probe set.
Denote the resulting invertible probe matrix by
$\mathbf V_{\mathrm{full}}\in\mathbb C^{n\times n}$.
The corresponding output-field matrix is
\begin{equation}
\mathbf Y_{\mathrm{full}}=\mathbf H\mathbf V_{\mathrm{full}}
=[\mathbf y_1,\ldots,\mathbf y_n]
\label{eq:lem-probe-response}
\end{equation}
From Fig.~\ref{fig:tx-rx-complementarity}, we have $\mathbf y_j=\mathbf H\mathbf v_j
=[Y_{1j},Y_{2j},\ldots,Y_{nj}]^{\mathsf T}$.
Write $I_{rj}=|Y_{rj}|^2$ for the single-probe intensities.

Taking $\mathbf v_1$ as the reference input,
consider the coherent superpositions
$\mathbf v_1+\mathbf v_j$ and
$\mathbf v_1+\mathrm i\mathbf v_j$,
for $j=2,\ldots,n$.
Their corresponding intensities are
\begin{equation}
\begin{aligned}
I_{r,1j}^{(+)}
&=|Y_{r1}+Y_{rj}|^2,
I_{r,1j}^{(+i)}
=|Y_{r1}+\mathrm iY_{rj}|^2.
\end{aligned}
\label{eq:lem-coded-intensity}
\end{equation}
For the normalized probe pairs in Section~\ref{sec:tx-rx-design},
the corresponding measured intensities are multiplied by two
before applying these formulas.

Expanding Eq.~(\ref{eq:lem-coded-intensity}) yields
\begin{equation}
\begin{aligned}
I_{r,1j}^{(+)}
&=I_{r1}+I_{rj}
+2\operatorname{Re}(Y_{r1}Y_{rj}^*),\\
I_{r,1j}^{(+i)}
&=I_{r1}+I_{rj}
+2\operatorname{Im}(Y_{r1}Y_{rj}^*).
\end{aligned}
\label{eq:lem-intensity-expansion}
\end{equation}

Consequently, the intra-row complex correlation
is recovered as
\begin{equation}
\begin{aligned}
C_{r,1j}
&=Y_{r1}Y_{rj}^*=\frac{I_{r,1j}^{(+)}-I_{r1}-I_{rj}}{2}+
\frac{\mathrm i}{2}
\left(
I_{r,1j}^{(+i)}-I_{r1}-I_{rj}
\right).
\end{aligned}
\label{eq:lem-column-correlation}
\end{equation}

Taking $Y_{r1}\neq0$ as the phase reference
for each row, the relative phases are given by
\begin{equation}
\arg(C_{r,1j}^*)
=
\arg(Y_{rj})-\arg(Y_{r1}),
\end{equation}
for nonzero $Y_{rj}$. Setting the reference
phase to zero yields
\begin{equation}
\widehat Y_{r1}=\sqrt{I_{r1}},
\quad
\widehat Y_{rj}
=\frac{C_{r,1j}^*}{\sqrt{I_{r1}}},
\quad j=2,\ldots,n.
\label{eq:lem-recovered-output}
\end{equation}
Therefore, all intra-row relative phases are
recovered, while an independent phase ambiguity
remains for each row. It follows that
\begin{equation}
\widehat{\mathbf Y}_{\mathrm{full}}
=
\mathbf D_{\boldsymbol\alpha}
\mathbf Y_{\mathrm{full}},
\label{eq:lem-output-ambiguity}
\end{equation}
where
\begin{equation}
\mathbf D_{\boldsymbol\alpha}
=
\operatorname{diag}
(e^{\mathrm i\alpha_1},\ldots,e^{\mathrm i\alpha_n}),
\quad
\alpha_r=-\arg(Y_{r1}).
\end{equation}

Since $\mathbf V_{\mathrm{full}}$ is invertible,
the TX-based channel estimate is given by
\begin{equation}
\widehat{\mathbf H}_{\mathrm{TX}}
=
\widehat{\mathbf Y}_{\mathrm{full}}\mathbf V_{\mathrm{full}}^{-1}
=
\mathbf D_{\boldsymbol\alpha}
\mathbf Y_{\mathrm{full}}\mathbf V_{\mathrm{full}}^{-1}
=
\mathbf D_{\boldsymbol\alpha}\mathbf H.
\label{eq:lem-input-phase-ambiguity}
\end{equation}

Thus, TX intensity measurements resolve the
intra-row phase ambiguities but cannot resolve
the inter-row phase ambiguities.
\hfill$\square$

\begin{lemma}
\label{lem:receiver-phase-recovery}
Given $\widehat{\mathbf H}_{\mathrm{TX}}
=\mathbf D_{\boldsymbol\alpha}\mathbf H$
from Lemma~\ref{lem:input-phase-recovery},
consider phase-modulated Fourier intensity
measurements on a single reference column of
$\mathbf Y_{\mathrm{full}}
=\mathbf H\mathbf V_{\mathrm{full}}$
containing no zero entries, indexed as the first
column without loss of generality.
For any integer $L_{\mathrm s}\geq3$, there exists
a family of $L_{\mathrm s}$ RX phase masks such that
the reference correlations $Y_{r1}Y_{11}^*$ can be
uniquely recovered, thereby determining the relative
row-phase offsets
\begin{equation}
\alpha_r-\alpha_1,\qquad r=2,\ldots,n,
\end{equation}
modulo $2\pi$, and hence determining
$\mathbf D_{\boldsymbol\alpha}$ up to a global
phase factor $e^{\mathrm i\alpha_1}$.
\end{lemma}

\noindent\textit{Proof.}
Let $\mathbf y_1=\mathbf H\mathbf v_1
=[Y_{11},\ldots,Y_{n1}]^{\mathsf T}$
denote the reference output field, as illustrated
in Fig.~\ref{fig:tx-rx-complementarity}.
Taking $Y_{r1}$ as the phase reference for the
$r$-th row yields $\alpha_r=-\arg(Y_{r1})$.
Define the inter-row correlations as
\begin{equation}
B_{rt}=Y_{r1}Y_{t1}^*
=\sqrt{I_{r1}I_{t1}}\,
e^{-\mathrm i(\alpha_r-\alpha_t)},
\qquad r,t=1,\ldots,n.
\label{eq:lem2-rx-correlation}
\end{equation}
These correlations contain the relative phases
between different spatial sampling positions
of the reference output field.

For a phase mask
$\boldsymbol\psi=(\psi_1,\ldots,\psi_n)^{\mathsf T}$,
where $\psi_r$ denotes the phase modulation at the
$r$-th spatial sampling position, the intensity
at the $m$-th Fourier-plane sampling position is
\begin{equation}
\begin{aligned}
I_m(\boldsymbol\psi)
&=\left|\sum_{r=1}^{n}
F_{mr}e^{\mathrm i\psi_r}Y_{r1}\right|^2=\sum_{r,t=1}^{n}
F_{mr}F_{mt}^*B_{rt}\,
e^{\mathrm i(\psi_r-\psi_t)}.
\end{aligned}
\label{eq:lem2-rx-intensity}
\end{equation}
The relative phase modulation $\psi_r-\psi_t$
provides distinct phase encoding of the interference
terms associated with the inter-row correlations
$B_{rt}$.

\begin{figure}[htbp]
\centering
\includegraphics[width=0.7\linewidth]
{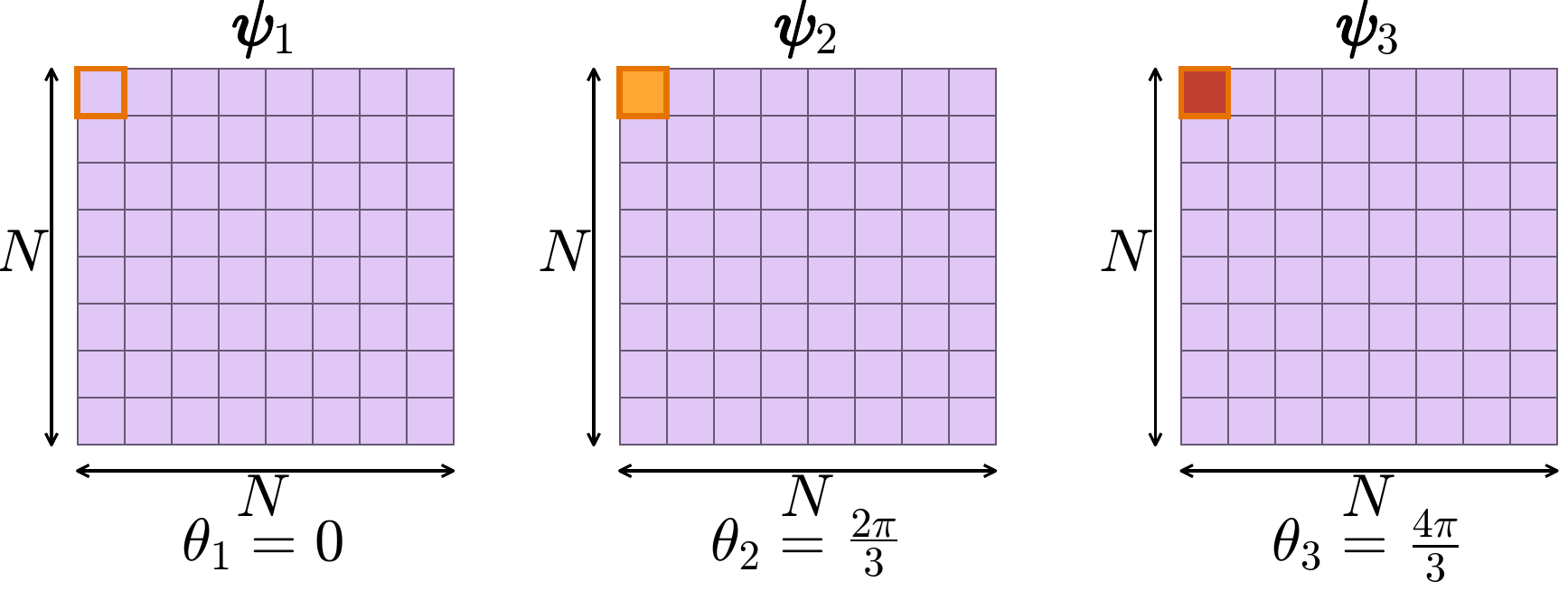}
\caption{
Illustration of three phase-stepping masks
($L_{\mathrm s}=3$).
The highlighted reference pixel undergoes phase shifts
of $0$, $2\pi/3$, and $4\pi/3$, respectively,
while all other pixels have zero phase shift.
}
\label{fig:three-phase-masks}
\end{figure}

To establish the recoverability of these correlations,
we select the first spatial sampling position as
the reference without loss of generality.
We then consider a uniformly spaced phase-stepping
sequence with $L_{\mathrm s}\geq3$:
\begin{equation}
\boldsymbol\psi_l=\theta_l\mathbf e_1,
\qquad
\theta_l=\frac{2\pi(l-1)}{L_{\mathrm s}},
\quad l=1,\ldots,L_{\mathrm s},
\label{eq:lem2-stepped-masks}
\end{equation}
where $\mathbf e_1=(1,0,\ldots,0)^{\mathsf T}$.
Phase modulation is applied exclusively to the
reference spatial sampling position.
An illustrative example with $L_{\mathrm s}=3$
is shown in Fig.~\ref{fig:three-phase-masks}.

Let
\begin{equation}
A_m=F_{m1}Y_{11},
\qquad
U_m=\sum_{t=2}^{n}F_{mt}Y_{t1},
\end{equation}
where $A_m$ and $U_m$ denote the Fourier-plane
field contributions from the reference spatial
position and all remaining positions, respectively.
The corresponding Fourier intensity is
\begin{equation}
\begin{aligned}
I_m(\boldsymbol\psi_l)
&=|e^{\mathrm i\theta_l}A_m+U_m|^2=|A_m|^2+|U_m|^2
+e^{\mathrm i\theta_l}A_mU_m^*
+e^{-\mathrm i\theta_l}A_m^*U_m.
\end{aligned}
\end{equation}

For uniformly spaced phase shifts with
$L_{\mathrm s}\geq3$, we have
\begin{equation}
\sum_{l=1}^{L_{\mathrm s}}e^{\mathrm i\theta_l}=0,
\qquad
\sum_{l=1}^{L_{\mathrm s}}e^{2\mathrm i\theta_l}=0.
\end{equation}
These identities allow the background and conjugate
interference terms to be eliminated through phase
demodulation.
For $L_{\mathrm s}=2$, the second identity does not
hold, making $L_{\mathrm s}=3$ the minimum number of
uniformly spaced phase steps for this demodulation
scheme.

Multiplying each intensity measurement by
$e^{\mathrm i\theta_l}$ and summing over all
phase masks yields
\begin{equation}
\begin{aligned}
\sum_{l=1}^{L_{\mathrm s}}e^{\mathrm i\theta_l}
I_m(\boldsymbol\psi_l)
&=L_{\mathrm s}A_m^*U_m=L_{\mathrm s}F_{m1}^*
\sum_{t=2}^{n}F_{mt}B_{t1}.
\end{aligned}
\label{eq:lem2-demodulation}
\end{equation}

Using the orthogonality of the Fourier transform,
\begin{equation}
\sum_{m=1}^{n}F_{mr}^*F_{mt}=\delta_{rt},
\qquad
|F_{m1}|^2=\frac{1}{n},
\end{equation}
and multiplying both sides of
Eq.~\eqref{eq:lem2-demodulation}
by $F_{mr}^*F_{m1}$ followed by summation over $m$,
we obtain
\begin{equation}
\begin{aligned}
&\sum_{m=1}^{n}F_{mr}^*F_{m1}
\sum_{l=1}^{L_{\mathrm s}}e^{\mathrm i\theta_l}
I_m(\boldsymbol\psi_l)=\frac{L_{\mathrm s}}{n}
\sum_{t=2}^{n}B_{t1}
\sum_{m=1}^{n}F_{mr}^*F_{mt}=\frac{L_{\mathrm s}}{n}
\sum_{t=2}^{n}B_{t1}\delta_{rt}=\frac{L_{\mathrm s}}{n}B_{r1},
\qquad r=2,\ldots,n.
\end{aligned}
\label{eq:lem2-closed-form}
\end{equation}
Hence, the reference correlations $B_{r1}$,
$r=2,\ldots,n$, can be uniquely recovered.

Since the reference column contains no zero
entries, $B_{r1}\neq0$. According to
Eq.~\eqref{eq:lem2-rx-correlation}, the relative
row-phase offsets are therefore given by
\begin{equation}
\alpha_r-\alpha_1
=-\arg(B_{r1})\pmod{2\pi},
\qquad r=2,\ldots,n.
\label{eq:lem2-row-phase}
\end{equation}

Consequently,
\begin{equation}
\mathbf D_{\boldsymbol\alpha}
=e^{\mathrm i\alpha_1}\mathbf D_{\boldsymbol\delta},
\end{equation}
where
\begin{equation}
\mathbf D_{\boldsymbol\delta}
=\operatorname{diag}
\left(
1,e^{\mathrm i(\alpha_2-\alpha_1)},\ldots,
e^{\mathrm i(\alpha_n-\alpha_1)}
\right)
\end{equation}
is uniquely determined by the RX intensity
measurements.
\hfill$\square$

\noindent\textit{Proof of
Theorem~\ref{thm:general-intensity-identification}.}
Combining the TX estimate in
Eq.~\eqref{eq:lem-input-phase-ambiguity} with the RX
phase correction obtained from the illustrative
three-step sequence in Eq.~\eqref{eq:lem2-closed-form} gives
$\mathbf D_{\boldsymbol\delta}^\dagger
\widehat{\mathbf H}_{\mathrm{TX}}
=e^{\mathrm i\alpha_1}\mathbf H$, which completes the proof
with $\vartheta=\alpha_1$.
\hfill$\square$

\section*{Supplementary Note S3. Output-Field Predictions for Scalar and Vector LG Beams}

\begin{figure*}[htbp]
    \centering
    \includegraphics[width=0.95\textwidth]
    {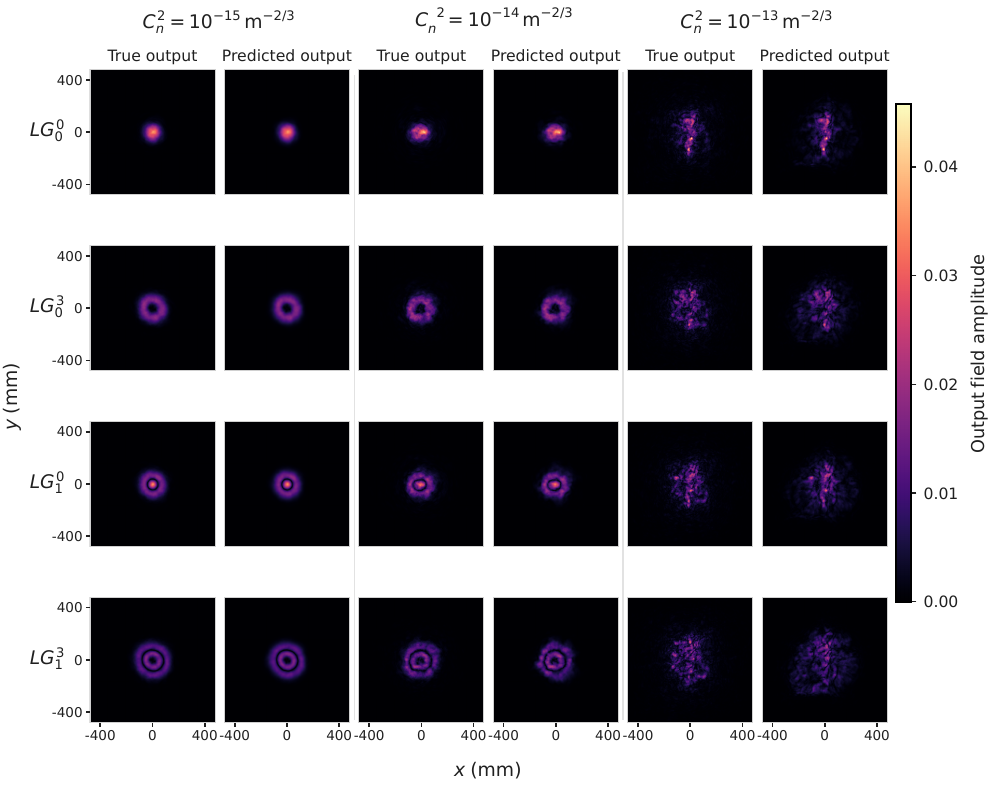}
    \caption{Output field amplitude distributions for representative
    LG input modes under different turbulence conditions.
    True output and predicted output correspond to propagation through
    the true channel $\mathbf H$ and the estimated channel
    $\widehat{\mathbf H}$, respectively.}
    \label{fig:S6_LG_output_amplitude}
\end{figure*}

\begin{figure*}[htbp]
    \centering
    \includegraphics[width=0.95\textwidth]
    {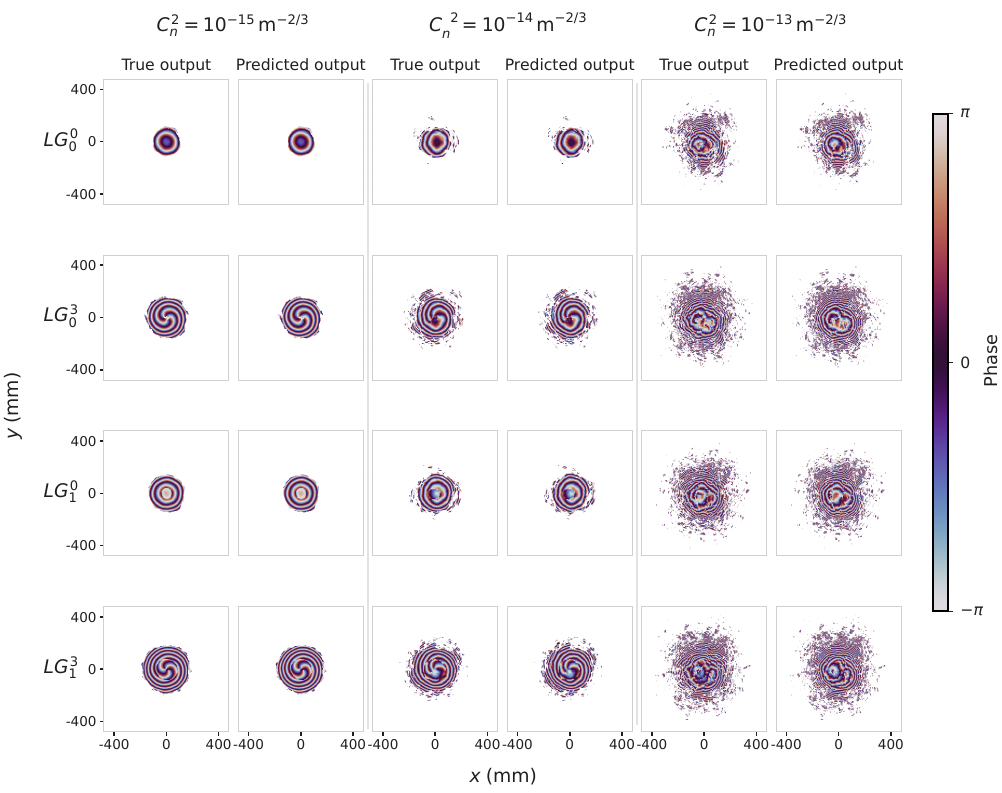}
    \caption{Output field phase distributions corresponding to
    Fig.~\ref{fig:S6_LG_output_amplitude}.}
    \label{fig:S7_LG_output_phase}
\end{figure*}

Figs.~\ref{fig:S6_LG_output_amplitude} and \ref{fig:S7_LG_output_phase} show the output-field amplitude and
phase distributions, respectively, for some LG
input modes under different turbulence conditions. Before propagation, each input mode is
normalized to unit power, such that
\begin{equation}
\operatorname{Tr}
\left(
\mathbf U_{\mathrm{in}}^\dagger
\mathbf U_{\mathrm{in}}
\right)=1.
\end{equation}
With $\mathbf x=\operatorname{vec}(\mathbf U_{\mathrm{in}})$,
the true and predicted output fields satisfy
\begin{equation}
\operatorname{vec}(\mathbf U_{\mathrm{out}})=\mathbf H\mathbf x,
\qquad
\operatorname{vec}(\widehat{\mathbf U}_{\mathrm{out}})
=\widehat{\mathbf H}\mathbf x.
\end{equation}

Let $E_x$ and $E_y$ denote the local complex
field components in the Cartesian polarization
basis, obtained through the polarization basis
transformation defined in the main text.
At each spatial sample, the circular components $E_R,E_L$
give $E_x=(E_R+E_L)/\sqrt{2}$ and
$E_y=\mathrm i(E_L-E_R)/\sqrt{2}$.
The corresponding local Stokes parameters
$S_0$, $S_1$, $S_2$, and $S_3$ are given by
\begin{equation}
\begin{aligned}
S_0 &= |E_x|^2+|E_y|^2,\\
S_1 &= |E_x|^2-|E_y|^2,\\
S_2 &= 2\operatorname{Re}(E_xE_y^*),\\
S_3 &= 2\operatorname{Im}(E_xE_y^*).
\end{aligned}
\label{eq:stokes-parameters}
\end{equation}
At positions with nonzero intensity ($S_0>0$),
the orientation angle $\psi$ and ellipticity angle
$\chi$ of the local polarization ellipse are
given by
\begin{equation}
\begin{aligned}
\psi &=
\frac{1}{2}\operatorname{atan2}(S_2,S_1),\\
\chi &=
\frac{1}{2}\arcsin\left(\frac{S_3}{S_0}\right),
\end{aligned}
\label{eq:polarization-ellipse}
\end{equation}
where $\psi$ is defined for $S_1^2+S_2^2>0$.
The minor-to-major axis ratio of the
polarization ellipse is given by $|\tan\chi|$.

\begin{figure*}[htbp]
    \centering
    \includegraphics[width=0.95\textwidth]
    {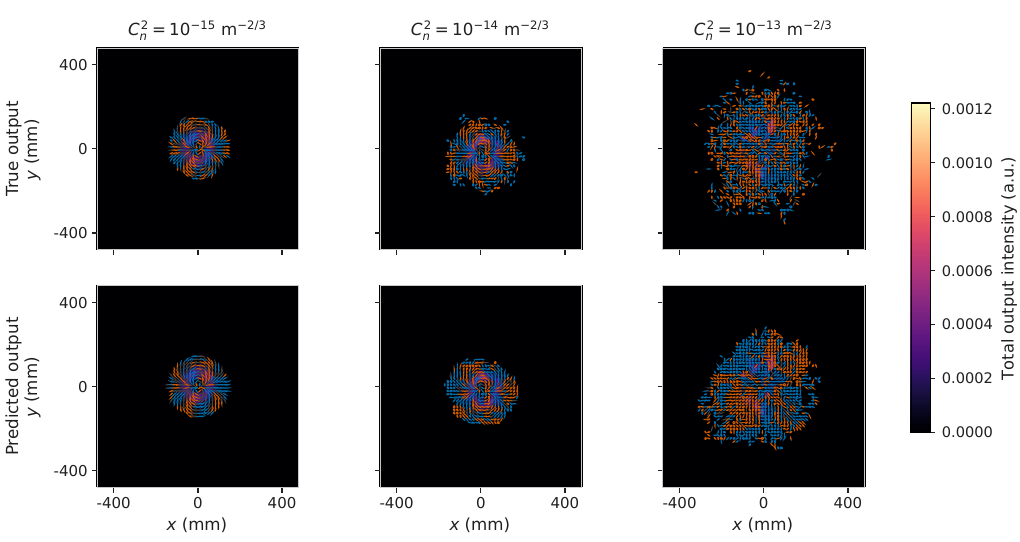}
    \caption{Output intensity distributions and spatial
    polarization textures of vector LG beams with
    $|\ell|=2$ under different turbulence strengths:
    $C_n^2=10^{-15}$, $10^{-14}$, and
    $10^{-13}\,\mathrm{m}^{-2/3}$.
    The upper and lower rows show the true and predicted
    output fields, respectively.}
    \label{fig:S9_vector_LG_cn2}
\end{figure*}

\begin{figure*}[htbp]
    \centering
    \includegraphics[width=0.95\textwidth]
    {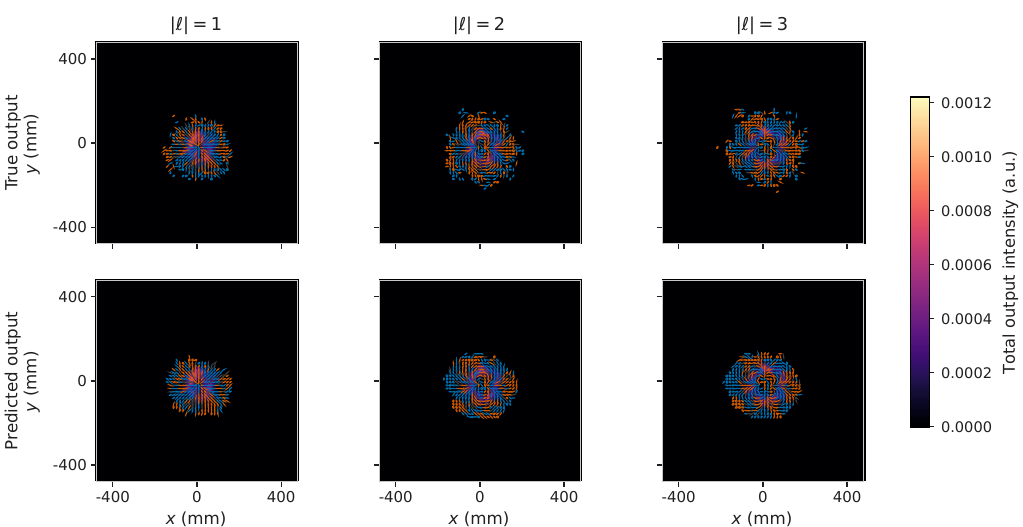}
    \caption{Output intensity distributions and spatial
    polarization textures of vector LG beams with
    $|\ell|=1,2,3$ at
    $C_n^2=10^{-14}\,\mathrm{m}^{-2/3}$.
    The upper and lower rows show the true and predicted
    output fields, respectively.}
    \label{fig:S10_vector_LG_oam}
\end{figure*}

Figures~\ref{fig:S9_vector_LG_cn2} and
\ref{fig:S10_vector_LG_oam} illustrate the
output intensity distributions and spatial polarization
textures of vector LG beams for different turbulence
strengths and OAM orders, respectively.
The background represents the total intensity $S_0$,
while the overlaid ellipses indicate the local
polarization states.
The displayed maps correspond to representative
realizations, whereas the fidelity statistics are
averaged over 20 independent turbulence realizations.

\clearpage

\renewcommand{\refname}{References}

\end{document}